\documentclass[11pt,oneside]{article}
\usepackage[T1]{fontenc}
\usepackage{amsfonts,latexsym,amsmath,amsthm,amssymb,bm,indentfirst}
\usepackage[numbers,sort&compress]{natbib}
\usepackage{array,booktabs,longtable,xcolor}
\usepackage[colorlinks=true,linkcolor=blue,citecolor=blue,urlcolor=blue]{hyperref}
\usepackage{tabularx}
\usepackage{microtype}

\newtheorem{theorem}{Theorem}[section]
\newtheorem{proposition}[theorem]{Proposition}
\newtheorem{lemma}[theorem]{Lemma}
\newtheorem{corollary}[theorem]{Corollary}
\newtheorem{definition}[theorem]{Definition}
\newtheorem{remark}[theorem]{Remark}

\numberwithin{equation}{section}
\renewcommand{\baselinestretch}{1.3}
\allowdisplaybreaks[1]
\newcommand{\Lip}{\operatorname{Lip}}
\newcommand{\Ent}{\operatorname{Ent}}
\newcommand{\Var}{\operatorname{Var}}
\newcommand{\Osc}{\operatorname{Osc}}
\newcommand{\CI}{\operatorname{CI}}
\newcommand{\EC}{\mathrm{EC}}
\newcommand{\dd}{\,d}

\begin{document}

\title{$L^q$-log-Sobolev and $L^q$-Poincar\'e inequalities via $\beta$-concentration}
\author{Denghui Wu$^{*}$, Chunhui Zhang}

\begin{NoHyper}
\footnotetext{$^{*}$\textit{Corresponding author.}}
\end{NoHyper}

\date{}
\maketitle

\begin{abstract}
This paper proves concentration criteria for tight $L^q$-log-Sobolev and $L^q$-Poincar\'e inequalities on complete separable metric probability spaces without smooth structure. Under the $\kappa$-convexity of relative entropy towards the reference measure $\mu$, we show that, $\beta$-concentration implies the $L^q$-log-Sobolev inequality, where retaining the logarithmic term allows a wider range of $\kappa$ than its optimal linearization. For $U_\sigma(z)=z\log^\sigma(e+z)$, under the convexity of $U_\sigma$-entropy towards $\mu$, the $\beta$-concentration implies a tight $L^q$-Poincar\'e inequality. We construct a measure $\mu$ on $[0,1]$, which has two entropy convexity towards $\mu$, although $\mathrm{CD}(K,\infty)$ fails for every finite $K$. We also give sufficient conditions for the two entropy assumptions.
\end{abstract}

\section{Introduction}\label{sec:intro}

This paper shows that the $\beta$-concentration of measure implies
the $L^q$-log-Sobolev or $L^q$-Poincar\'e inequality under the respective entropy
assumptions and different $\beta>0$.
The argument follows the chain: the $\beta$-concentration of measure
implies the non-tight transport inequality, which
combined with the $p$-HWI inequality, derives the non-tight $L^q$-log-Sobolev
or non-tight $L^q$-Poincar\'e inequality, and then tightens these inequalities.
We distinguish the concentration exponent $\beta>0$, the transport
exponent $p>1$, and its conjugate $q=p/(p-1)$.

Let $(X,d,\mu)$ be a complete separable metric probability space.
For $\beta,a,M$, we say that $\mu$ satisfies
the $\beta$-concentration inequality $\CI_\beta(a,M)$,
if for every Borel set $A\subset X$ with $\mu(A)\ge1/2$,
\begin{equation}\label{eq:conc}
\mu(A^r)\ge1-Me^{-ar^\beta},\qquad  \forall r\ge0,
\end{equation}
where $A^r=\{x\in X:d(x,A)\le r\}$.

Let $\Ent_\mu$ be the entropy functional defined by
\[
\Ent_\mu(f)=\int_X f\log f\dd\mu-\left(\int_X f\dd\mu\right) \log\left(\int_X f\dd\mu\right),
\qquad f\ge0.
\]
with the convention $0\log 0 = 0$, and set ${\rm Ent}_\mu(f) = +\infty$ otherwise.
For $q\in [1,2]$, we say $(X,d,\mu)$ verifies the log-Sobolev inequality with positive constant $C$,
written by $\mathrm{LSI}_q(C)$, if for all bounded Lipschitz functions $f$,
\begin{equation}
{\rm Ent}_\mu(|f|^q) \le C \int |D^-f|^q d\mu,
\end{equation}
where the one-side gradient $|D^-f|$
(also called the descending slope, see, e.g., \cite{Kell}) is defined by
\begin{equation}\label{eq:slopes}
|D^-f|(x)=\limsup_{\substack{y\to x}}
\frac{[f(y)-f(x)]_{-}}{d(x,y)}, \quad\text{ with }[r]_{-}=\max\{0,-r\},
\end{equation}
when $x$ is an accumulation point, and $|D^-f|=0$ at every isolated point.
In particular, we write ${\rm LSI}(C)={\rm LSI}_2(C)$.
For the Gaussian measure, Gross \cite{Gross} proved
the sharp log-Sobolev inequality $\mathrm{LSI}(2)$.
Bobkov and Zegarlinski \cite{BZ05} studied $L^q$-log Sobolev inequalities
for $q\in[1,2]$.

In \cite{OV}, Otto and Villani proved that $\mathrm{LSI}(C)$ implies Talagrand's inequality, possibly with different constants,
which in turn deduces the Gaussian concentration inequality $\CI_2(a,M)$
by Marton's argument \cite{Marton86}.
This hierarchy can be reversed under the curvature condition
\begin{equation}\label{eq1.4}
{\rm Ric}+{\rm Hess} V\succeq K{\rm Id},
\end{equation}
where $d\mu=e^{-V}dx$ and $K\leq0$.
Note that if $K>0$, Bakry and Ledoux \cite{BL96} proved that
$\mu$ satisfies the Gaussian isoperimetric inequality with constant $1/\sqrt K$,
which in turn implies $\mathrm{LSI}(C)$ for some constant $C>0$ due to Ledoux \cite{Ledoux94,Ledoux00}.
From sufficiently strong Gaussian exponential integrability,
${\rm LSI}(C)$ was proved by Wang
\cite{Wang97} for $2|K|/a<1$, which was improved to $|K|/(2a)<1$ in \cite{Wang01}.
E. Milman \cite{Milman09,Milman10,Milman12}
proved the implication from $\CI_2(a,M)$ with $|K|/(2a)<1$ to
the Gaussian isoperimetric inequality with constant $\sqrt{C/a}$
where $C$ depends solely on $a,M,K$. In particular $\mu$ satisfies ${\rm LSI}(2C/a)$.
Gozlan, Roberto and Samson \cite{GRS} proved that if
\begin{equation}\label{curvature threshold}
\frac{|K|}{2a}<\tau_M:=\frac{\log2}{(2\sqrt{M}+\sqrt{\log2})^2},
\end{equation}
$\CI_2(a,M)$ implies ${\rm LSI}(C)$ on some non-smooth structures, such as length spaces.
The analogous equivalence of the exponential concentration inequality $\CI_1(a,M)$ and Poincar\'e inequality has been established
by Cheeger \cite{Cheeger70}, Buser \cite{Buser82},
Ledoux \cite{Ledoux04}, Gromov and V. Milman \cite{GM83}, and
E. Milman \cite{Milman09,MilmanInvent09} and others.

For conjugate exponents $p \geq 2$ and $1 < q \leq 2$, it was proved in \cite{BEHM}
that the $L^q$-log-Sobolev inequalities imply tight
Talagrand's inequalities $W_p(\nu,\mu)^p\le C H(\nu\mid\mu)$ for $1< q\leq 2$.
These inequalities in turn imply concentration of the form $\exp(-ar^p)$, due to Marton \cite{Marton86,Marton96}.
For converse results in the smooth setting under \eqref{eq1.4}, see \cite{Milman10,Milman12}.
The semigroup method developed by Bakry and Ledoux \cite{BL96}
was also used to show the implication from
$L^p$-Talagrand's inequality to the $L^q$-log-Sobolev inequality;
see e.g. \cite{Ledoux11,BGL14,Milman09,GGM05,Wang05,Wang08}.
For $p>2$, Barthe and Kolesnikov \cite{BK}
proved that $\int_{\mathbb R^d}e^{a|x|^p}\dd\mu<\infty$
for some $a>\frac Lp$ implies a tight $q$-logarithmic Sobolev
inequality if $\nabla^2V(x)\ge-(K+L|x|^{p-2}){\rm Id}$, with $K,L\ge0$.

On metric spaces in which closed balls are compact,
the relations between the $L^q$-log-Sobolev inequalities and transport inequality were studied in \cite{GRS14}.
In Polish spaces, Fontbona, Gozlan, and Jabir \cite{FGJ}
established that the {\it shifted} $p$-concentration inequality
is equivalent to the non-tight transport inequality, which is
for every $p>1$, the existence of finite $C,D$ such that
\[W_p(\nu,\mu)^p\le C H(\nu\mid\mu)+D.\]

In this paper, we replace the curvature condition with
the displacement convexity of the generalized entropy $\mathcal U_U$ (defined below).

Let $p>1$ and $q=p/(p-1)$.
For Borel probability measures $\mu,\nu$, their $L^p$-Wasserstein distance is defined by
\begin{equation}\label{eq:wp}
W_p(\nu,\mu)^p=\inf_{\pi\in\Pi(\nu,\mu)} \int_{X\times X}d(x,y)^p\dd\pi(x,y),
\end{equation}
where $\Pi(\nu,\mu)$ denotes the couplings of $\nu$ and $\mu$.
We denote by $\mathcal P(X)$ the class of Borel probability measures,
and $\mathcal P_p(X)$ the subclass of $\mathcal P(X)$ with finite $p$-th moment.
We also use $T_p(\nu,\mu)=W_p(\nu,\mu)^p$.

Let $X$ be a geodesic space, and ${\rm Geo}(X)$ be the space of
constant-speed geodesics $\gamma$ on $[0,1]$, and $e_t(\gamma)=\gamma_t$, $t \in [0,1]$.
For $\nu_0,\nu_1\in\mathcal P_p(X)$, a $p$-optimal dynamic plan
from $\nu_0$ to $\nu_1$ is a Borel probability measure $\Pi$ on
${\rm Geo}(X)$ such that $(e_0,e_1)_\#\Pi$ is an optimal
coupling for the cost $d(\gamma_0,\gamma_1)^p$, where $\#$ denotes pushforward.
Its interpolation $\nu_t=(e_t)_\#\Pi$ is a constant-speed
$W_p$-geodesic, and
\[
d(\gamma_s,\gamma_t)=|s-t|d(\gamma_0,\gamma_1),\qquad
\int d(\gamma_0,\gamma_1)^p\dd\Pi = W_p(\nu_0,\nu_1)^p.
\]
See \cite{ABS} for more information about dynamic transport plans and Wasserstein geodesics.

Let $\Lip_b(X)$ be the real-valued bounded Lipschitz functions on $X$.
For a convex function $U:[0,\infty)\to\mathbb R$
with superlinear growth, i.e., $\lim_{z\to\infty}U(z)/z=+\infty$, we define
\[\mathcal U_U(\nu)=\int_X U(f)\dd\mu, \]
if $\nu\ll\mu$ with $\nu=f\mu$, and
$\mathcal U_U(\nu)=+\infty$ otherwise.

In this paper, we prove the following HWI inequality from an entropy
interpolation inequality along a $p$-optimal dynamic plan.
It adapts \cite[Lemma~4.9]{Kell} to the density class
\begin{equation}\label{eq:density-class}
\mathcal D= \left\{ f\in\Lip_b(X): \int_X f\dd\mu=1,\ \inf_Xf>0 \right\},
\end{equation}
without a compactness assumption on the metric space $X$.
Since every $f\in\mathcal D$ takes values in $[a_0,a_1]\subset(0,\infty)$,
we have $f\mu\in\mathcal P_p(X)$ whenever $\mu\in\mathcal P_p(X)$ and $p>1$.

\begin{proposition}\label{app:hwi}
Let $p>1$, $q=p/(p-1)$, $\kappa\in\mathbb R$, $\mu\in\mathcal P_p(X)$,
and let $X$ be a geodesic metric space.
Let $U$ be a finite, superlinear convex function on $[0,\infty)$,
with $U(0)=0$ and $U\in C^2((0,\infty))$. For $f\in\mathcal D$,
assume that a $p$-optimal dynamic plan $\Pi$ from $\nu=f\mu$ to $\mu$
induces an interpolation satisfying, for $t\in[0,1]$,
\begin{equation}\label{app:entropy-interpolation}
\mathcal U_U(\nu_t)\le(1-t)\mathcal U_U(\nu)+tU(1)-\frac \kappa2t(1-t)W_p(\nu,\mu)^2.
\end{equation}
Then
\begin{equation}\label{app:hwi-formula}
\mathcal U_U(\nu)-U(1)
\le W_p(\nu,\mu)I_{q,U}(\nu\mid\mu)^{\frac{1}{q}}-\frac \kappa2W_p(\nu,\mu)^2,
\end{equation}
where the generalized Fisher information $I_{q,U}(\nu\mid\mu)$ is defined by
\[I_{q,U}(\nu\mid\mu)=\int_X f[U''(f)]^q|D^-f|^q\dd\mu.\]
\end{proposition}

When $U(z)=z\log z$, the entropy $\mathcal U_{U}(\nu)$
is denoted by $H(\nu\mid\mu)$ for brevity, which is just the Boltzmann entropy,
also called the relative entropy.
In this case, we also write
$I_q(\nu\mid\mu):=I_{q,U}(\nu\mid\mu)=\int_X f^{1-q}|D^-f|^q\dd\mu.$

\begin{definition}\label{def:ec}
Let $p>1$, $\kappa\in\mathbb R$, and $\mu\in\mathcal P_p(X)$.
We say that $(X,d,\mu)$ satisfies $\EC_p(\kappa)$ if $X$ is
geodesic and, for every $f\in\mathcal D$ with $\nu=f\mu$,
there exists a $p$-optimal dynamic plan from $\nu$ to $\mu$
whose interpolation satisfies
\begin{equation}\label{eq:ec-boltz}
H(\nu_t\mid\mu)
\le (1-t)H(\nu\mid\mu)
-\frac{\kappa}{2}t(1-t)W_p(\nu,\mu)^2,
\qquad t\in[0,1].
\end{equation}
\end{definition}

For comparison, we say that the Boltzmann entropy $H(\cdot\mid\mu)$ is globally $K$-convex
along $W_p$-geodesics if $\nu_0,\nu_1\in\mathcal P_p(X)$ with
$H(\nu_i\mid\mu)<\infty$, $i=0,1$, can be joined by a $W_p$-geodesic $(\nu_t)_{t\in[0,1]}$ such that, for  every $t\in[0,1]$,
\begin{equation}\label{eq:global-ec}
 H(\nu_t\mid\mu)
 \le (1-t)H(\nu_0\mid\mu)+tH(\nu_1\mid\mu)
 -\frac K2t(1-t)W_p(\nu_0,\nu_1)^2.
\end{equation}
For $p=2$, this is just the $\mathrm{CD}(K,\infty)$ condition.

In Definition~\ref{def:ec}, the constant $\kappa$ is independent
of both $f$ and $t$.
As shown in Proposition~\ref{mod:cd-entropy}, the geometric condition
$\mathrm{CD}(K,N)$ with $1<N<\infty$
implies $\EC_p(\min\{K,0\})$ for $p\ge2$.
If $K\ge0$, then $\EC_p(0)$ holds for every $p>1$.
For $p=2$, an $\infty$-Ricci curvature with lower bound $K$
in the sense of \cite[Definition~1.9]{GRS} (which is $\mathrm{CD}(K,\infty)$)
is also a sufficient condition to $\EC_2(\kappa)$.
Examples satisfying $\EC_p(\kappa)$ for general $p$ are given
in Section~\ref{mod:section}.

By Proposition~\ref{app:hwi} with $U(z)=z\log z$,
the entropy convexity condition $\EC_p(\kappa)$ implies the following
$p$-HWI inequality:
\begin{equation}\label{eq:hwi-boltz}
H(\nu\mid\mu)
\le W_p(\nu,\mu)I_q(\nu\mid\mu)^{\frac{1}{q}}
-\frac{\kappa}{2}W_p(\nu,\mu)^2.
\end{equation}
Under the entropy convexity condition $\EC_p(\kappa)$,
the first main result presents that the $\CI_\beta(a,M)$
implies the $L^q$-log-Sobolev inequality.

\begin{theorem}\label{main:lsi}
Let $p\ge2$, $\beta\ge p$, and $\kappa\le0$.
Assume $\CI_\beta(a,M)$ and $\EC_p(\kappa)$.
If
\begin{equation}\label{eq:main-threshold}
\frac{|\kappa|}{2a^{2/\beta}}
<\tau^{\log}_{p,\beta}(M):=\sup_{\substack{A,B>0\\ A>1\ \text{if }\beta=p}}
\frac{\log2}
{(A^{q/\beta}+B^{q/\beta})^{2/q}
[\log2+b^{\log}_{p,\beta,M}(A,B)]^{2/p}},
\end{equation}
where $A,B$ are optimization parameters and
$b^{\log}_{p,\beta,M}$ is defined in \eqref{tr:boltz-log-defect}, then there exists a finite constant $C=C(p,\beta,a,M,\kappa)>0$ such that
\begin{equation}\label{eq:main-lsi}
\Ent_\mu(|f|^q)
\le C\int_X|D^-f|^q\dd\mu,
\qquad f\in\Lip_b(X).
\end{equation}
\end{theorem}

For $\beta\ge p\ge2$ and $M>0$,
Proposition~\ref{lsi:log-improvement} shows that
$\tau^{\log}_{p,\beta}(M)>\tau_{p,\beta}(M)$,
where $\tau_{p,\beta}(M)$ is the optimized threshold
obtained by replacing $\log(1+x)$ with $x$ in
\eqref{tr:boltz-log-defect}.
In particular, when $p=\beta=2$, the Cauchy--Schwarz
inequality shows that the linearized threshold is attained
at $A-1=B=\sqrt{M/\log 2}$. Hence
\[
\tau^{\log}_{2,2}(M)>\tau_{2,2}(M)
=\frac{\log 2}{(\sqrt{\log 2}+2\sqrt M)^2}
=\tau_M.
\]
Thus, for $\kappa=K\le0$, condition
\eqref{eq:main-threshold} is strictly weaker than
the condition of Gozlan, Roberto and Samson
\cite{GRS} in \eqref{curvature threshold}.

To describe the results about $L^q$-Poincar\'e inequality,
we set $U_\sigma(z)=z\log^\sigma(e+z)$ for given $\sigma\ge1$.

\begin{definition}
Let $p>1$, $X$ be geodesic, and $\mu\in\mathcal P_p(X)$.
We say that the $U_\sigma$-entropy is convex towards $\mu$
along $p$-optimal dynamic plans, if, for every
$f\in\mathcal D$ with $\nu=f\mu$, there exists a
$p$-optimal dynamic plan $\Pi$ from $\nu$ to $\mu$
such that, with $\nu_t=(e_t)_\#\Pi$,
\begin{equation}\label{eq:ec-u}
\mathcal U_{U_\sigma}(\nu_t)
\le (1-t)\mathcal U_{U_\sigma}(\nu)+tU_\sigma(1),
\qquad t\in[0,1].
\end{equation}
\end{definition}

By Proposition~\ref{app:hwi}, with $U=U_\sigma$ and $\kappa=0$,
\eqref{eq:ec-u} implies the $U_\sigma$-HWI inequality:
for every $f\in\mathcal D$ with $\nu=f\mu$,
\begin{equation}\label{eq:hwi-u}
\mathcal U_{U_\sigma}(\nu)-U_\sigma(1)
\le W_p(\nu,\mu)
I_{q,U_\sigma}(\nu\mid\mu)^{\frac{1}{q}}.
\end{equation}
We show in Proposition~\ref{mod:cd-entropy} that
the metric space with ${\rm CD}(K,N)$ for $K\ge0$
satisfies \eqref{eq:ec-u}.
Under the condition \eqref{eq:ec-u}, we have

\begin{theorem}\label{main:poincare}
Let $p>1$, $\sigma\geq 1$, and $\beta\geq \frac{p}{\sigma}\geq 1$.
Assume $\CI_\beta(a,M)$ and $U_\sigma$-entropy convexity
\eqref{eq:ec-u} holds for every $f\in\mathcal D$.
Then there is a constant $0<D=D(p,\beta,\sigma,M)<\infty$
such that, for every $f\in\Lip_b(X)$,
\begin{equation}\label{eq:main-poincare}
\int_X\left|f-\int_X f\dd\mu\right|^q\dd\mu\le Da^{-\frac{q}{\beta}}\int_X|D^-f|^q\dd\mu.
\end{equation}
In particular, under the $U_p$-HWI assumption ($\sigma=p$),
the result holds for every $\beta\ge1$.
\end{theorem}

In the proof of Theorem~\ref{main:poincare}, $\beta\sigma\ge p$ is sharp for
non-tight $U_\sigma$ transport inequality derived from concentration inequality,
while $\sigma\le p$ is required by the energy estimate in the inverse substitution.
For $p=2$, \eqref{eq:main-poincare} is the classical Poincar\'e inequality.

Under the geometric assumptions of \cite[Theorem~1.14]{GRS}, Proposition~1.11 therein
gives the $U_2$-HWI inequality for $p=2$. Thus, under $\CI_1(a,M)$,
Theorem~\ref{main:poincare} with $p=q=\sigma=2$ and $\beta=1$
recovers the Poincar\'e conclusion in \cite{GRS} with the same $a^{-2}$ dependence
of the Poincar\'e constant.

Section~\ref{sect2} gives the preliminary lemmas.
Section~\ref{tr:section} establishes the non-tight transport
inequalities and their exponent restrictions.
Sections~\ref{lsi:section} and~\ref{poi:section} prove the two
main theorems.
Section~\ref{mod:section} presents the cusp example,
and geometric sufficient conditions for the entropy assumptions.

\section{Preliminaries}\label{sect2}

In this section, we present basic properties of descending slopes,
and a criterion for Poincar\'e inequalities based on a small entropy
defect in Corollary \eqref{poi:small-entropy}.
We also prove Proposition \eqref{app:hwi},
which illustrates the relation between entropy interpolation and HWI type inequalities.
We work on a complete separable metric probability space $X$.

Let $f:X \rightarrow \mathbb R$ be a function.
A Borel function $\rho:X \rightarrow[0,\infty]$ is an upper gradient of $f$,
if for every absolutely continuous curve $\gamma\colon[0,1]\to X$ and all $0\le s<t\le1$,
\[
|f(\gamma_t)-f(\gamma_s)|
\leq \int_s^t \rho(\gamma_r)|\dot\gamma_r|\,dr.
\]
The next lemma shows that the descending slope is an upper gradient.

\begin{lemma}\label{app:upper}
For $f\in\Lip_b(X)$, the descending slope $|D^-f|$ is a bounded Borel upper gradient of
both $f$ and $|f|$.
\end{lemma}

\begin{proof}
By the separability of $X$, we select a sequence $\{y_i\}_{i=1}^\infty$
of a countable dense subset of $X$. By the definition, we have
\[
|D^-f|(x)=\inf_{k\ge1}
\sup_{\{j\,\mid\,0<d(x,y_j)<1/k\}}\frac{[f(y_j)-f(x)]_-}{d(x,y_j)},
\]
where the supremum of an empty family is zero.
For each $j,k$, $[f(y_j)-f(\cdot)]_{-}$ and $\frac{1}{d(\cdot,y_j)}$ are Borel measurable functions on $\{x\in X:0<d(x,y_j)<1/k\}$,
and then $\frac{[f(y_j)-f(\cdot)]_{-}}{d(\cdot,y_j)}$ is Borel.
Thus $|D^-f|$ is Borel, and $|D^-f|\le{\rm Lip}_d(f)$.

Let $\gamma$ be an absolutely continuous curve.
Since $f$ is Lipschitz, $f\circ\gamma$ is absolutely continuous. At almost every
$r\in(0,1)$, both $(f\circ\gamma)'(r)$ and $|\dot\gamma_r|$ exist.
In the case that $(f\circ\gamma)'(r)\ne0$ and $|\dot\gamma_r|(r)>0$,
we take $h<0$ when $(f\circ\gamma)'(r)>0$, and $h>0$ otherwise. Then
\begin{equation}\label{eq2.1}
|(f\circ\gamma)'(r)|=\limsup_{h\to0}\frac{[(f\circ\gamma)(r+h)-(f\circ\gamma)(r)]_-}{|h|}
\leq |D^-f|(\gamma_r) ~ |\dot\gamma_r|(r).
\end{equation}
In the case $(f\circ\gamma)'(r)=0$ and $|\dot\gamma_r|(r)>0$,
the above bound holds immediately.
If $|\dot\gamma_r|(r)=0$, Lipschitz continuity gives $(f\circ\gamma)'(r)=0$.
Integrating \eqref{eq2.1} over $[s,t]$ proves the upper gradient inequality of $f$.
The same inequality of $|f|$ follows from
$\bigl||(f\circ\gamma)(t)|-|(f\circ\gamma)(s)|\bigr|\le|(f\circ\gamma)(t)-(f\circ\gamma)(s)|.$
\end{proof}

The local slope is defined by
$|Dh|(x)=\limsup_{y\to x}\frac{|h(y)-h(x)|}{d(x,y)}$,
when $x$ is not an isolated point, and $|Dh|=0$ otherwise.

\begin{proposition}\label{app:real}
Let $0<q<\infty$ and $f\in{\rm Lip}_b(X)$. There exist
$h_n\in{\rm Lip}_b(X)$ such that $0\le h_n\le\|f\|_\infty$,
$h_n\to |f|$ $\mu$-almost everywhere, and
\begin{equation}\label{app:real-energy}
  \limsup_{n\to\infty}\int_X |D^-h_n|^q\,d\mu
  \le \limsup_{n\to\infty}\int_X |Dh_n|^q\,d\mu
  \le \int_X |D^-f|^q\,d\mu.
\end{equation}
Moreover, for fixed constants $L,r,A,B\ge0$, each of the inequalities
\begin{align}
  {\rm Ent}_\mu(|f|^q)
  &\le L\int_X |D^-f|^q\,d\mu+r\int_X |f|^q\,d\mu,\label{eq2.3}\\
  \int_X |f|^q\,d\mu
  &\le A\int_X |D^-f|^q\,d\mu
    +B\left(\int_X |f|\,d\mu\right)^q\label{eq2.4}
\end{align}
holds for all real-valued $f\in{\rm Lip}_b(X)$ with the same
constants whenever it holds for all nonnegative $f\in{\rm Lip}_b(X)$.
\end{proposition}

\begin{proof}
Write $M=\|f\|_\infty=\sup_X|f|$ and $d_*=\min\{d,1\}$.
The metric $d_*$ is complete, induces the same topology as $d$, and
agrees with $d$ at distances less than one. In particular, the local and
descending slopes are unchanged.
A bounded $d$-Lipschitz function
is $d_*$-Lipschitz with ${\rm Lip}_{d_*}(f)\le\max\{{\rm Lip}_d(f),2M\}$,
whereas a $d_*$-Lipschitz function is $d$-Lipschitz.
By Lemma~\ref{app:upper}, $|D^-f|$ is an upper gradient of $|f|$ for $d_*$.

Set $\tilde q=\max\{2,q\}$. By $f\in {\rm Lip}_b (X)$, $|f|$ and $|D^-f|$ belong to $L^{\tilde q}(\mu)$.
By \cite[Proposition~4.3, Theorem~7.4, and Section~8.1]{AGS},
the minimal ${\tilde q}$-weak upper gradient $s_{\tilde q}$ of $|f|$ satisfies
$s_{\tilde q}\le |D^-f|$ $\mu$-almost everywhere, and there are globally
$d_*$-Lipschitz functions $f_n$ such that
\begin{equation}\label{app:ags}
f_n\longrightarrow |f|\quad\text{in }L^{\tilde q}(\mu),
\qquad |Df_n|\longrightarrow s_{\tilde q}\quad\text{in }L^{\tilde q}(\mu).
\end{equation}
Then $f_n$ and $|Df_n|$ converge in measure $\mu$.
Select an $\mu$-almost-everywhere convergent subsequence,
also denoted by $f_{n}$.
Let $T_M(a)=\min\{M,\max\{a,0\}\}$ and set $h_n=T_M\circ f_n$.
Since $T_M$ is $1$-Lipschitz, we have $h_n\in{\rm Lip}_b(X)$, $0\le h_n\le M$,
$h_n\to |f|$ $\mu$-almost everywhere, and
\[
  |D^-h_n|\le |Dh_n|\le |Df_n|,\qquad\text{on }X.
\]
Since ${\tilde q}\ge q$ and $\mu(X)=1$, \eqref{app:ags} gives
$\int_X\bigl||Df_n|-s_{\tilde q}\bigr|^q\,d\mu\to0$.
For $q\ge1$, the continuity of the $L^q$ norm shows
$\int_X |Df_n|^q\,d\mu\to\int_X s_{\tilde q}^q\,d\mu$.
For $0<q<1$, the same conclusion follows from
$|a^q-b^q|\le |a-b|^q$ for $a,b\ge0$.
Together with $s_{\tilde q}\le |D^-f|$, this proves \eqref{app:real-energy}.

Finally, by the assumption, \eqref{eq2.3} and \eqref{eq2.4} hold
for nonnegative functions $h_n$.
By the bounded convergence theorem, we have
\[
\int_X h_n\,d\mu\longrightarrow\int_X |f|\,d\mu,\qquad
\int_X h_n^q\,d\mu\longrightarrow\int_X |f|^q\,d\mu.
\]
Letting $\Phi(z)=z\log z$ for $z>0$ and $\Phi(0)=0$,
the continuity of $\Phi$ on $[0,M^q]$ and the bounded convergence theorem
also give
\[
  {\rm Ent}_\mu(h_n^q)
  =\int_X\Phi(h_n^q)\,d\mu
     -\Phi\!\left(\int_X h_n^q\,d\mu\right)
  \longrightarrow {\rm Ent}_\mu(|f|^q).
\]
Taking the limsup on the right-hand side of the assumed inequality about $h_n$
and using \eqref{app:real-energy}, we get the claim.
\end{proof}

Note that $|D^-(|f|)|\le|D^-f|$ fails to hold pointwise. Indeed, for
$f(x)=-1+\min\{|x|,1/2\}$ on $\mathbb R$, the two slopes at zero
are $1$ and $0$, respectively.
Proposition~\ref{app:real} addresses the issue with an approximation argument.

\begin{lemma}\label{app:trunc}
For $f\in\Lip_b(X)$ and $m\in\mathbb R$, let
$u=\max\{f-m,0\}$ and $v=\min\{f-m,0\}$. Then
\begin{gather}\label{app:trunc-identity}
|D^-u| = |D^-f| \,\mathbf1_{\{f>m\}},\qquad |D^-v| = |D^-f| \,\mathbf1_{\{f\le m\}},
\end{gather}
and for every $q>0$,
\[\int_X|D^-u|^q\dd\mu+\int_X|D^-v|^q\dd\mu = \int_X|D^-f|^q\dd\mu.\]
\end{lemma}

\begin{proof}
On each of the open sets $\{f>m\}$ and $\{f<m\}$, one truncation
agrees locally with $f-m$ and the other is zero. At $f(x)=m$, the
function $u$ attains its minimum, so $|D^-u|(x)=0$, while for $v$ we have
$[v(y)-v(x)]_-=[f(y)-f(x)]_-$ for every $y$. This proves
\eqref{app:trunc-identity}, and integration gives the energy identity.
\end{proof}

For every nondecreasing $L$-Lipschitz $\phi$, the definition of the decreasing slope gives
$|D^-(\phi\circ f)|\le L|D^-f|$.
If also $\phi\in C^1$, we have $|D^-(\phi\circ f)|=\phi'(f)|D^-f|$.

For $q\geq1$, we set $\chi_q=2^{|q-2|}$.
The centering operator $P:h\rightarrow (h-\int h\dd\mu)$ has norm at most $2$ on $L^1(\mu)$ and $L^\infty(\mu)$, and at most $1$ on $L^2(\mu)$, namely,
$||Ph||_{L^{q}(\mu)}\leq  c_q ||h||_{L^{q}(\mu)}$ for $h\in L^{q}(\mu)$,
where $c_1=2, c_2=1$ and $c_\infty=2$.
Riesz-Thorin interpolation on $[1,2]$ and $[2,\infty]$ gives
$\|P\|_{q\to q}\leq 2^{|1-2/q|}$.
Raising to the $q$-th power, we get
\begin{equation}\label{poi:centering}
\int_X\left|h-\int_X h\dd\mu\right|^q\dd\mu
\le \chi_q\int_X|h|^q\dd\mu.
\end{equation}

Suppose that $\int|h|^q\dd\mu\le C_0\int_X|D^-h|^q\dd\mu$ whenever $h\in\Lip_b(X)$ and $\mu\{h\ne0\}\le1/2$.
For a median $m_f$, both $\{f>m_f\}$ and $\{f<m_f\}$ have mass at
most $1/2$. Therefore, applying the assumed estimate to $\max\{f-m_f,0\}$ and
$\min\{f-m_f,0\}$, and then Lemma~\ref{app:trunc}, we get
\begin{align}\label{app:median-reduction}
\int|f-m_f|^q\dd\mu\le C_0\int_X|D^-f|^q\dd\mu.
\end{align}
This, combined with \eqref{poi:centering} for $h=f-m_f$, implies
\begin{equation}\label{eq:median-reduction}
\int_X\left|f-\int_X f\dd\mu\right|^q\dd\mu
\le\chi_q C_0\int_X|D^-f|^q\dd\mu.
\end{equation}

In tightening the functional inequality, we need the next estimate.

\begin{lemma}\label{lsi:small-support}
If $g\ge0$ is integrable and vanishes outside $A$, with
$0<\mu(A)\le1$, then
\[
\Ent_\mu(g)\geq\Big(\int g\dd\mu\Big)\log\Big(\frac{1}{\mu(A)}\Big).
\]
\end{lemma}

\begin{proof}
The result holds trivially if $\int g\dd\mu=0$, as both sides vanish.
We next consider the case $\int g\dd\mu>0$.
Recall that the function $h(t)=t\log t$ for $t>0$ is convex.
Then Jensen's inequality for the conditional probability $\mu(\,\cdot\,\cap A)/\mu(A)$ gives
$$\frac{\int g\log g\dd\mu}{\mu(A)}\geq
\frac{\int g\dd\mu}{\mu(A)} \log\Big(\frac{\int g\dd\mu}{\mu(A)}\Big),$$
which is the required result.
\end{proof}

As an immediate consequence, we get
\begin{corollary}\label{poi:small-entropy}
Let $1\le q<\infty$. Suppose that $L\ge0$, $0\le r<\log2$, and
\[
\Ent_\mu(h^q)\le L\int_X|D^-h|^q\dd\mu+r\int h^q\dd\mu
\]
for every nonnegative $h\in\Lip_b(X)$. Then, for every real $f\in\Lip_b(X)$,
\begin{align*}
 \int|f-m_f|^q\dd\mu
 &\le\frac{L}{\log2-r}\int_X|D^-f|^q\dd\mu,\\
 \int_X\left|f-\int_X f\dd\mu\right|^q\dd\mu
 &\le\frac{\chi_q L}{\log2-r}\int_X|D^-f|^q\dd\mu.
\end{align*}
\end{corollary}

\begin{proof}
Proposition~\ref{app:real} extends the assumption to real functions.
For $\mu\{h\ne0\}\le1/2$, Lemma~\ref{lsi:small-support} gives
$(\log2-r)\int|h|^q\dd\mu\le L\int_X|D^-h|^q\dd\mu$, including the case
$h=0$ almost everywhere.
The conclusions follow from
\eqref{app:median-reduction} and \eqref{eq:median-reduction} with $C_0=L/(\log2-r)$.
\end{proof}

\begin{remark}\label{poi:entropy-endpoint}
The strict restriction $r<\log 2$ in Corollary~\ref{poi:small-entropy} is necessary in general.
To see the reason, let $X=\{a,b\}$ with $d(a,b)=1$ and $\mu(\{a\})=\mu(\{b\})=1/2$.
We first check the condition of the defective entropy inequality when $r=\log 2$.
For $f_0\ge0$, we write $\bar f_0=\int_X f_0\dd\mu=(f_0(a)+f_0(b))/2$.
If $\bar f_0>0$, the value of $f_0$ is at most $2\bar f_0$, then
\[
\Ent_\mu(f_0)
=\frac12\sum_{x\in\{a,b\}}f_0(x)\log\frac{f_0(x)}{\bar f_0}
\le(\log 2)\bar f_0 .
\]
The bound still holds trivially for $f_0(x)=0$.
Then we get the condition by taking $f_0=|h|^q$, even with $L=0$.

Since the points are isolated, every function $f$ on $X$ is Lipschitz
and $|D^-f|=0$ at both points for every $f$.
If $f=\mathbf 1_{\{a\}}$, then its mean is $\sum\limits_{x\in\{a,b\}}f(x)/2=1/2$ and $|f|^q=f$, hence
\[
\int_X |f-1/2|^q\dd\mu=2^{-q},\qquad
\Ent_\mu(|f|^q)=\tfrac12\log 2=(\log 2)\int_X |f|^q\dd\mu .
\]
The defect term accounts for the entire entropy of $f$.
The above quantities cannot be dominated by the slope energy of $f$
as $|D^-f|=0$.
That is, the slope energy cannot give either the
centered $q$-Poincar\'e bound or the tight $q$-log-Sobolev bound.
\end{remark}

Let us prove the first main result.
\begin{proof}[Proof of Proposition \ref{app:hwi}]
Since $\mu\in \mathcal P_p(X)$ and $f\in \Lip _b(X)$,
we get $\nu\in \mathcal P_p(X)$.
Since the $L^p$-Wasserstein distance $W_p$ is finite on $\mathcal P_p(X)$,
it follows from \eqref{app:entropy-interpolation} that
$\mathcal U_U(\nu_t)<+\infty$ for $0<t<1$.
By the definition of $\mathcal U_U$, this gives $\nu_t=\rho_t\mu$ for
some probability density $\rho_t$.
For $e_t(\gamma)=\gamma_t$ we have
$(e_t)_\#\Pi=\nu_t$ and $(e_0)_\#\Pi=\nu_0=\nu$. The supporting line inequality at $f$ yields
\begin{equation}\label{eq2.10}
\mathcal U_U(\nu_t)-\mathcal U_U(\nu_0)\ge\int U'(f)(\rho_t-f)\dd\mu=\int[U'(f(\gamma_t))-U'(f(\gamma_0))]\dd\Pi.
\end{equation}
Here $U'(f)$ is bounded since the range of $f$ lies in a compact interval $[a_0,a_1]\subset(0,\infty)$.
Rearranging \eqref{app:entropy-interpolation} gives
\begin{equation}\label{app:endpoint-bound}
\mathcal U_U(\nu_0)-U(1)\le-\frac{\mathcal U_U(\nu_t)-\mathcal U_U(\nu_0)}{t}-\frac \kappa2(1-t)W_p(\nu,\mu)^2.
\end{equation}
On nonconstant geodesics, we set
\[
A_t(\gamma)= \frac{[U'(f(\gamma_0))-U'(f(\gamma_t))]_+}{d(\gamma_0,\gamma_t)},
\]
and $A_t=0$ on constant geodesics.
Since $d(\gamma_0,\gamma_t)=td(\gamma_0,\gamma_1)$,
it follows from \eqref{eq2.10} and
H\"older's inequality and optimality that
\begin{equation}\label{eq2.12}
-\frac{\mathcal U_U(\nu_t)-\mathcal U_U(\nu_0)}{t}\le\int A_t d(\gamma_0,\gamma_1)\dd\Pi \le W_p(\nu,\mu)\left(\int A_t^q\dd\Pi\right)^{\frac{1}{q}}.
\end{equation}
Since $f\in\mathcal D$ takes values in some interval $[a_0,a_1]\subset(0,\infty)$,
the mean value theorem and the monotone chain rule give
\[
0\le A_t\le\Lip(f)\max_{[a_0,a_1]}U'',\qquad
\limsup_{t\to0^+}A_t \le U''(f(\gamma_0))|D^-f|(\gamma_0).
\]
By $(e_0)_\#\Pi=\nu$, and the reverse Fatou theorem, along any sequence $t_n\to0^+$, it yields
\[
\limsup_n\int A_{t_n}^q\dd\Pi \le\int[U''(f)]^q|D^-f|^q f\dd\mu=I_{q,U}(\nu\mid\mu).
\]
Together with $\nu_0=\nu$ and the upper limit about $t\to0^+$ in \eqref{app:endpoint-bound} and \eqref{eq2.12},
the above estimate implies \eqref{app:hwi-formula}.
\end{proof}

Note that \eqref{eq:hwi-boltz} follows from $\EC_p(\kappa)$,
by choosing $U(z)=z\log z$ in Proposition \ref{app:hwi},
and \eqref{eq:hwi-u} follows from \eqref{eq:ec-u} by taking $U=U_\sigma$ and $\kappa=0$ in Proposition \ref{app:hwi}.

\section{Concentration and non-tight transport inequalities}\label{tr:section}

In this section, we establish the non-tight transport
inequalities from the concentration inequality and
prove the optimality of the exponent.
Let $U:[0,\infty)\to\mathbb R$ be finite, convex, lower semicontinuous, and superlinear, throughout this section.

\subsection{Non-tight transport inequality and its dual formulation}
Assume $U(1)\ge0$, then Jensen's inequality gives $\mathcal U_U(\nu)\ge0$,
if $\nu=f\mu$ be a probability measures in the metric space $(X,d,\mu)$.

\begin{definition}\label{tr:non-tight-definition}
For $p\geq1$ and $c_1,c_2\ge0$, we say that $(X,d,\mu)$ satisfies
the non-tight transport inequality $\mathbf{T}_{p,U}(c_1,c_2)$
if, for every $\nu\in\mathcal P(X)$,
\begin{equation}\label{tr:non-tight}
T_p(\nu,\mu)\le c_1\mathcal U_U(\nu)+c_2.
\end{equation}
For $c_1=0$ the right-hand side means $c_2$.
When $U(x)=x\log x$, we denote this inequality by $\mathbf{T}_p(c_1,c_2)$, and when $c_2=0$, by $\mathbf{T}_p(c_1)$.
\end{definition}

Let $\mathcal{B}_b(X)$ denote the bounded Borel functions on $X$.
For $p>1$, $t>0$, $f\in \mathcal{B}_b(X)$,
we define the Hopf-Lax infimum convolution with cost $d^p$ by
\begin{equation}\label{tr:qt}
Q_tf(x)=\inf_{y\in X}\left\{f(y)+\frac{d(x,y)^p}{pt^{p-1}}\right\},~~\forall~x\in X.
\end{equation}
For bounded $f$, let $\Osc(f)=\sup_X f-\inf_X f$.
We show the regularity of $Q_tf$ as follows.

\begin{lemma}\label{tr:median}
For $t>0$, $Q_t$ maps $\mathcal{B}_b(X)$ into $\Lip_b(X)$.
For $s,t>0$ and $f\in \mathcal{B}_b(X)$,
\begin{equation}\label{tr:semigroup}
Q_{t+s}f\le Q_t(Q_sf),\qquad -f\le Q_t(-Q_tf).
\end{equation}
\end{lemma}

\begin{proof}
By \eqref{tr:qt}, we have $\inf_X f\le Q_tf\le f$.
Let $x\in X$ be fixed.
For every $0<\varepsilon\le1$, it follows from  \eqref{tr:qt} that
there exists $y$ such that
$Q_tf(x)+\varepsilon\geq f(y)+\frac{d(x,y)^p}{pt^{p-1}}$,
which, together with $Q_tf\le f$ and $\varepsilon\le1$,
shows $d(x,y)\leq [pt^{p-1}(\Osc(f)+1)]^{1/p}=:R$.
For any point $x'$ with $d(x,x')\le1$, the same point $y$ has the property
that
\begin{align*}
Q_tf(x')\le f(y)+\frac{d(x',y)^p}{pt^{p-1}},
~~Q_tf(x)\ge f(y)+\frac{d(x,y)^p}{pt^{p-1}}-\varepsilon.
\end{align*}
It follows from the convexity of the function $t\rightarrow t^p$
and $|d(x',y)-d(x,y)|\leq d(x,x')$ that
\[
Q_tf(x')-Q_tf(x)\leq \frac{|d(x',y)^p-d(x,y)^p|}{pt^{p-1}}+\varepsilon
\leq t^{1-p}(R+1)^{p-1}d(x,x')+\varepsilon.
\]
Exchanging $x$ and $x'$ and letting $\varepsilon\to0^+$,
we get the Lipschitz estimate.
For $d(x,x')>1$, the Lipschitz estimate follows from the fact
\[
|Q_tf(x')-Q_tf(x)|
\le \sup_X f-\inf_X f
=\operatorname{Osc}(f)
\le \operatorname{Osc}(f)\,d(x,x').
\]

For $x,y,z\in X$, the triangle inequality and convexity yield
\[
\frac{d(x,z)^p}{(t+s)^{p-1}}
\le\frac{d(x,y)^p}{t^{p-1}}+\frac{d(y,z)^p}{s^{p-1}},
\]
which, upon taking infima, implies the first inequality in \eqref{tr:semigroup}.
The second follows by rearranging
$Q_tf(y)\le f(x)+d(x,y)^p/(pt^{p-1})$ and taking the infimum over $y$.
\end{proof}

For the Hopf-Lax infimum convolution $Q_tf$, the corresponding one-function Kantorovich duality is
\begin{equation}\label{tr:dual}
\frac{T_p(\nu,\mu)}{pt^{p-1}} = \sup_{f\in\Lip_b(X)} \left\{ \int Q_tf\dd\nu-\int f\dd\mu \right\}.
\end{equation}
The identity holds in the extended-real sense for arbitrary probabilities,
without moment assumptions. Indeed, Kantorovich duality
\cite[Theorem~2.1]{GL} identifies the left-hand side with the supremum
of $\int u\dd\nu+\int v\dd\mu$ over bounded continuous pairs
$(u,v)$ satisfying $u(x)+v(y)\le c_t(x,y)$, where
$c_t(x,y)=d(x,y)^p/(pt^{p-1})$. For such a pair, set
$\widetilde v(y)=\inf_x\{c_t(x,y)-u(x)\}=Q_t(-u)(y)$.
The regularization in Lemma~\ref{tr:median} gives
$\widetilde v\in\Lip_b(X)$, and the dual constraint yields
$v\le\widetilde v$ and $u\le Q_t(-\widetilde v)$.
Thus $f=-\widetilde v$ gives a value in \eqref{tr:dual} at least
$\int u\dd\nu+\int v\dd\mu$.
Conversely, $Q_tf(x)-f(y)\le c_t(x,y)$ gives weak duality.
The supremum in \eqref{tr:dual} has the same value over all
bounded Borel $f$. This larger class contains $\Lip_b(X)$, and weak
duality gives the same upper bound for every bounded Borel function.

For $h\in \mathcal{B}_b(X)$, we define the entropy dual by
\begin{equation}\label{tr:lambda}
\Lambda_{\mu,U}(h)
=\sup_{\eta\in\mathcal P(X)}
\left\{\int_X h\dd\eta-\mathcal U_U(\eta)\right\}.
\end{equation}
Using the conjugate transform $U^*(s)=\sup_{z\ge0}\{sz-U(z)\}$,$s\in \mathbb{R}$, we have
\begin{equation}\label{tr:Legendre-lambda}
\Lambda_{\mu,U}(h)\le\int_X U^*(h)\dd\mu,
\qquad h\in \mathcal{B}_b(X).
\end{equation}

\begin{theorem}\label{tr:dual-nontight}
Let $p>1$ and let $U$ be finite, convex, lower semicontinuous and
superlinear on $[0,\infty)$, with $U(1)=0$.
Let $c_1>0$, $c_2\ge0$, and $t_{c_1}=(c_1/p)^{1/(p-1)}$.
Then $\mathbf{T}_{p,U}(c_1,c_2)$ holds if and only if
\begin{equation}\label{tr:dual-nontight-form}
\Lambda_{\mu,U}(Q_{t_{c_1}}f)
\le\int_X f\dd\mu+\frac{c_2}{c_1},
\qquad\text{for every }f\in\Lip_b(X).
\end{equation}
\end{theorem}

\begin{proof}
Taking $\eta=\mu$ in \eqref{tr:lambda} and using
$\mathcal U_U(\mu)=U(1)=0$, we obtain
\[
\Lambda_{\mu,U}(h)\ge\int_X h\dd\mu.
\]
For bounded $h$, any measure $\nu$ with
$\mathcal U_U(\nu)=+\infty$ contributes $-\infty$
to the supremum in \eqref{tr:lambda} and may therefore
be omitted. For such measures, \eqref{tr:non-tight}
holds automatically since $c_1>0$.

Since $pt_{c_1}^{p-1}=c_1$, Kantorovich duality
\eqref{tr:dual} shows that $\mathbf{T}_{p,U}(c_1,c_2)$
is equivalent to
\[
\int_X Q_{t_{c_1}}f\dd\nu-\mathcal U_U(\nu)
\le\int_X f\dd\mu+\frac{c_2}{c_1}
\]
for every $\nu\in\mathcal P(X)$ of finite $U$-entropy
and every $f\in\Lip_b(X)$.

Taking the supremum over $\nu$ gives
\eqref{tr:dual-nontight-form}.
Conversely, by the definition of $\Lambda_{\mu,U}$,
\eqref{tr:dual-nontight-form} implies the displayed
inequality for each such $\nu$.
Taking the supremum over $f$ and using \eqref{tr:dual}
yields $\mathbf{T}_{p,U}(c_1,c_2)$.
\end{proof}

\subsection{From concentration to non-tight transport inequalities}

Let $\alpha:[0,\infty)\to[0,\infty)$ be a nonincreasing Borel
function. We write $\CI(\alpha)$ if, for every Borel set $A\subset X$
with $\mu(A)\ge1/2$,
\[\mu(A^r)\ge1-\alpha(r),\qquad \forall r\ge0.\]

We next express concentration in terms of $Q_t$.

\begin{proposition}\label{tr:median-tail}
Let $p>1$.
A probability measure $\mu$ satisfies $\CI(\alpha)$ if and only if,
for every $f\in \mathcal{B}_b(X)$, every median $m_f$, $t>0$
and $u\ge0$,
\begin{equation}\label{tr:tail-general}
\mu\{Q_tf>m_f+u\}
\le\alpha\bigl((pt^{p-1}u)^{\frac{1}{p}}\bigr).
\end{equation}
If $\mu$ satisfies $\CI(\alpha)$, then for every
$f\in\mathcal B_b(X)$ and $t>0$, any median $m_{Q_tf}$
of $Q_tf$ satisfies
\begin{equation}\label{tr:median-general}
m_{Q_tf}-\int_X f\dd\mu
\le J_\alpha(t):=
\int_0^\infty
\alpha\left((pt^{p-1}u)^{\frac{1}{p}}\right)\,du.
\end{equation}
\end{proposition}

\begin{proof}
Let $A=\{f\le m_f\}$. We have $\mu(A)\ge1/2$ and for every $x\in X$,
\[
Q_tf(x)
= \inf\limits_{y\in X} \left\{f(y)+\frac{d(x,y)^p}{pt^{p-1}}\right\}
\leq \inf\limits_{y\in A} \left\{f(y)+\frac{d(x,y)^p}{pt^{p-1}}\right\}
\leq m_f+\frac{d(x,A)^p}{pt^{p-1}}.
\]
Letting $r=(pt^{p-1}u)^{1/p}$, we have $r^p/(pt^{p-1})=u$,
and for $x\in A^r$, $Q_tf(x)\leq m_f+\frac{r^p}{pt^{p-1}}$.
Thus $\{Q_tf>m_f+u\}$ lies outside $A^{(pt^{p-1}u)^{1/p}}$.
Then concentration $\CI(\alpha)$ gives \eqref{tr:tail-general}.

Conversely, let $A$ be Borel with $\mu(A)\ge1/2$, and fix
$r\ge0$ and $t>0$. If $L>u=r^p/(pt^{p-1})$, then
the function $f=L\mathbf{1}_{X\setminus A}$ has median zero
as $\mu(f\le0)=\mu(A)\ge\tfrac12$ and $\mu(f\ge0)=1.$
We can prove that for every $x\in X$,
\[
Q_tf(x)=\min\left\{L,\frac{d(x,A)^p}{pt^{p-1}}\right\}.
\]
Then for $x\in A^r$, $Q_tf(x)\leq u$, which yields
$\{Q_tf>u\}=X\setminus A^r$. Then \eqref{tr:tail-general} shows $\CI(\alpha)$.

Now take $h=-Q_tf$, which has median $-m=-m_{Q_tf}$.
The second inequality in \eqref{tr:semigroup} gives $-f\le Q_th$.
By integrating the positive part and applying \eqref{tr:tail-general}, we get
\[
m-\int f\dd\mu\le\int[Q_th+m]_+\dd\mu
=\int_0^\infty\mu\{Q_th>-m+u\}\,du\le J_\alpha(t).
\]
\end{proof}

For $\alpha(r)=Me^{-ar^\beta}$, write
$k_t=a(pt^{p-1})^{\beta/p}$. By computation, we get
\begin{equation}\label{eq3.10}
J_\alpha(t)=
M\Gamma\left(1+\frac{p}{\beta}\right)
k_t^{-\frac{p}{\beta}}.
\end{equation}

Note that the two estimates in proposition \ref{tr:median-tail}
play different roles.
The tail of $Q_{t_1}h$ controls the entropy dual,
whereas the median of $h=Q_{t_2}f$ is
controlled by $\int f\dd\mu$. Combining them gives the following
proposition, which extends the quadratic-cost case in \cite[Theorem~2.19]{GRS}.

\begin{proposition}\label{tr:general}
Let $p>1$ and let $U$ be finite, convex, lower semicontinuous and
superlinear on $[0,\infty)$, with $U(1)=0$.
Assume that $\mu$ satisfies $\CI(\alpha)$,
and for $t_1>0$,
\begin{align}
J_U(t_1):=\int_0^\infty(U^*)'_+(u)
\alpha((pt_1^{p-1}u)^{\frac{1}{p}})\,du<\infty.\label{tr:ju}
\end{align}
Then we have $\mu\in\mathcal P_p(X)$, and for every $\nu\in\mathcal P(X)$ and $t_2>0$,
\begin{equation}\label{tr:general-bound}
\begin{split}
W_p(\nu,\mu)^p\le c\mathcal U_U(\nu)
+c(U^*(0)+J_U(t_1)+J_\alpha(t_2)),\qquad
c=p(t_1+t_2)^{p-1}.
\end{split}
\end{equation}
\end{proposition}

\begin{proof}
Since $U^*$ is convex and $U^*(u)\ge 2u-U(2)$, its right derivative
\[
(U^*)'_+(u)
\geq \frac{U^*(u)-U^*(0)}{u}
\geq 2-\frac{U(2)+U^*(0)}{u}>1,
\]
for all sufficiently large $u$.
Thus \eqref{tr:ju} gives $J_\alpha(t_1)=\int_0^\infty
\alpha((pt_1^{p-1}u)^{\frac{1}{p}})\,du<\infty$.
With the substitution $u=r^p/(pt_1^{p-1})$, we obtain
\begin{equation}\label{tr:ja}
\int_0^\infty r^{p-1}\alpha(r)\,dr=t_1^{p-1}J_\alpha(t_1)=t_2^{p-1}J_\alpha(t_2)<\infty,
\end{equation}
for every $t_2>0$.
Choose $x_0\in X$ and $R>0$ such that
$\mu(B(x_0,R))\ge1/2$. By concentration,
$\mu\{d(x_0,\cdot)>R+r\}\le\alpha(r)$ for all $r\ge0$.
Since $R+r\le(R+1)r$ for $r\ge1$, the layer-cake formula gives
\[
\begin{aligned}
\int_X d(x_0,x)^p\dd\mu(x)
&=p\int_0^\infty t^{p-1}\mu\{d(x_0,\cdot)>t\}\,dt\\
&\le (R+1)^p+p(R+1)^{p-1}
\int_1^\infty r^{p-1}\alpha(r)\,dr<\infty.
\end{aligned}
\]
Hence $\mu\in\mathcal P_p(X)$.

For a given $f\in\Lip_b(X)$, we let $m$ be a median of $h=Q_{t_2}f$.
By the monotonicity in \eqref{tr:semigroup} and the translation covariance from $\Lambda_{\mu,U}$, it gives
\begin{equation}\label{tr:fenchel-lambda}
\Lambda_{\mu,U}(Q_{t_1+t_2}f)\le m+\Lambda_{\mu,U}(Q_{t_1}h-m).
\end{equation}
Superlinearity of $U$ makes $U^*$ finite on $\mathbb R$.
Let $m=m_{Q_{t_2}f}$.
As a convex nondecreasing function, $U^*$ is locally absolutely continuous,
then
\[
U^*(Q_{t_1}h-m)\le U^*(0)+\int_0^\infty (U^*)'_+(u)\,\mathbf1_{\{Q_{t_1}h-m>u\}}\,du.
\]
Integrating with respect to $\mu$ and using \eqref{tr:Legendre-lambda} and Tonelli's theorem, we get
\begin{equation*}
\Lambda_{\mu,U}(Q_{t_1}h-m)
\leq U^*(0)+\int_0^\infty (U^*)'_+(u)\,\mu({\{Q_{t_1}h-m>u\}})\,du
\leq U^*(0)+J_U(t_1).
\end{equation*}
where the last inequality follows from \eqref{tr:tail-general}.
Using \eqref{tr:fenchel-lambda} and the fact $m\le\int f\dd\mu+J_\alpha(t_2)$ given in Proposition \ref{tr:median-tail},
it gives
\begin{equation}\label{tr:conjugate-integral}
\Lambda_{\mu,U}(Q_{t_1+t_2}f)
\le\int f\dd\mu+U^*(0)+J_U(t_1)+J_\alpha(t_2).
\end{equation}
Since $t_c=t_1+t_2$ and $U^*(0)\ge-U(1)=0$,
the result \eqref{tr:general-bound} follows from
Theorem~\ref{tr:dual-nontight}.
\end{proof}

\subsection{Explicit transport bounds for \texorpdfstring{$H(\cdot\mid\mu)$}{H}
and \texorpdfstring{$U_\sigma$}{U-sigma}}

For $\widehat U_{\mathrm B}(z)=z\log z-z+1$, the affine correction $1-z$ integrates to zero over the measure $\mu$,
when $z=\frac{d\nu}{d\mu}$ for probability measure $\nu$.
Consequently, $\mathcal U_{\widehat U_{\mathrm B}}=H(\cdot\mid\mu)$.
For bounded $h$, $Z=\int_X e^h\,d\mu\in (0,\infty)$, then
$g=e^h/Z$ is a probability density, which attains the entropy dual.
Indeed, the entropy dual is the maximum of
\[
\int_X hf\,d\mu-\int_X f\log f\,d\mu=\log Z-\int_X f\log\frac{f}{g}\,d\mu
\]
over all probability densities $f$.
Since $\int_X f\log\frac{f}{g}\,d\mu=H(f\,d\mu\mid g\,d\mu)\geq0$
by convexity of $x\to x\log x$, and $\mathcal U_{\widehat U_{\mathrm B}}=H(\cdot\mid\mu)$,
this implies that
\begin{equation}\label{eq3.16}
\Lambda_{\mu,\widehat U_{\mathrm B}}(h)=\log\int e^h\dd\mu.
\end{equation}
Note that this identity sharpens the pointwise Fenchel bound.
Indeed, since \(\widehat U_{\mathrm B}^*(s)=e^s-1\), for every density $f$,
and every $x$, the Fenchel inequality implies
$h(x)f(x)-\widehat U_{\mathrm B}(f(x))\le e^{h(x)}-1,$
which implies $\Lambda_{\mu,\widehat U_{\mathrm B}}(h)\le \int_X e^h\,d\mu-1$.

For $\beta\ge p>1$, we set
\[
A=k_{t_1}=a(pt_1^{p-1})^{\frac{\beta}{p}},
\qquad
B=k_{t_2}=a(pt_2^{p-1})^{\frac{\beta}{p}}
\]
and define $\mathcal A_{p,\beta}=(1,\infty)$ when $\beta=p$, and
$\mathcal A_{p,\beta}=(0,\infty)$ when $\beta>p$.
For $A\in\mathcal A_{p,\beta}$ and $B>0$, we define
\begin{equation}\label{tr:boltz-log-defect}
b^{\log}_{p,\beta,M}(A,B)
=\log\bigl(1+MF_{p,\beta}(A)\bigr)+MG_{p,\beta}(B),
\end{equation}
where
\[
F_{p,\beta}(A)=\int_0^\infty e^{u-Au^{\frac{\beta}{p}}}\,du,
\qquad
G_{p,\beta}(B)=\Gamma\left(1+\frac{p}{\beta}\right)
B^{-\frac{p}{\beta}}.
\]
When $\beta=p$, $F_{p,p}(A)=1/(A-1)$ for $A>1$.
When $\beta>p$, $F_{p,\beta}(A)$ is finite for every $A>0$,
since $u-Au^{\beta/p}\le-Au^{\beta/p}/2$
for sufficiently large $u$.

\begin{proposition}\label{tr:boltz}
Assume $\mu$ satisfies $\CI_\beta(a,M)$ with $\beta\ge p>1$.
For every admissible pair $A,B$, the space $(X,d,\mu)$ satisfies $\mathbf{T}_p(c_1,c_2)$, with positive finite coefficients
\[
c_1=a^{-p/\beta}\bigl(A^{q/\beta}+B^{q/\beta}\bigr)^{p-1},\qquad
c_2=c_1b^{\log}_{p,\beta,M}(A,B).
\]
\end{proposition}

\begin{proof}
For the given $A,B$, choose the times
$t_1=p^{-1/(p-1)}(A/a)^{q/\beta},$ and $t_2=p^{-1/(p-1)}(B/a)^{q/\beta}.$
Then, $p(t_1+t_2)^{p-1}=c_1$.
For a fixed $f\in\Lip_b(X)$, let $m$ be a median of $h=Q_{t_2}f$.
Lemma~\ref{tr:median} and Proposition~\ref{tr:median-tail} give
$Q_{t_1+t_2}f\le Q_{t_1}h$ and, for every $u\ge0$,
\begin{equation}\label{eq3.18}
\mu\{Q_{t_1}h>m+u\}\le Me^{-Au^{{\beta}/{p}}},\qquad
m-\int_X f\dd\mu\le MG_{p,\beta}(B).
\end{equation}
Since $e^z\le1+\int_0^{z_+}e^u\,du$, where $z_+=\max\{z,0\}$,
Tonelli's theorem and \eqref{eq3.18} give
\[
\begin{aligned}
\int_X e^{Q_{t_1}h-m}\dd\mu
\le 1+\int_0^\infty
e^u\mu\{Q_{t_1}h>m+u\}\,du
\le 1+M\int_0^\infty e^{u-Au^{\frac{\beta}{p}}}\,du
=1+MF_{p,\beta}(A).
\end{aligned}
\]
Using $Q_{t_1+t_2}f\le Q_{t_1}h$ and the median estimate
in \eqref{eq3.18}, we obtain
\[
\begin{aligned}
\log\int_X e^{Q_{t_1+t_2}f}\dd\mu
\le m+\log\left(1+MF_{p,\beta}(A)\right)
\le\int_X f\dd\mu+b^{\log}_{p,\beta,M}(A,B).
\end{aligned}
\]
Since $p(t_1+t_2)^{p-1}=c_1$ and
$c_2=c_1b^{\log}_{p,\beta,M}(A,B)$,
\eqref{eq3.16} and Theorem~\ref{tr:dual-nontight}
yield $\mathbf{T}_p(c_1,c_2)$.
\end{proof}

Note that Proposition \ref{tr:boltz} is an improved extension of \cite[Corollary~2.20]{GRS}.
Using the fact $\log(1+MF_{p,\beta}(A))\leq MF_{p,\beta}(A)$,
we get from Proposition \ref{tr:boltz} that
\begin{equation}\label{tr:boltz-linearized}
W_p(\nu,\mu)^p
\le a^{-\frac{p}{\beta}}\big(A^{\frac{q}{\beta}}+B^{\frac{q}{\beta}}\big)^{p-1}
\bigl[H(\nu\mid\mu)+M(F_{p,\beta}(A)+G_{p,\beta}(B))\bigr].
\end{equation}
For every admissible $A,B$, the logarithmic defect is strictly smaller,
as $F_{p,\beta}(A)>0$.
If $p=\beta=2$ and $v>1$, taking $A=(v+1)/2$ and $B=(v-1)/2$
in \eqref{tr:boltz-linearized} gives
\[
W_2(\nu,\mu)^2 \le\frac vaH(\nu\mid\mu)+\frac{4Mv}{a(v-1)},
\]
which corresponds to \cite[Corollary~2.20]{GRS}.

We also note that the proof in Proposition \ref{tr:boltz} also applies with
the concentration profile $\alpha(r)=\min\{1/2,Me^{-ar^\beta}\}$,
since $\mu(A^r)\ge1/2$ when $\mu(A)\ge1/2$.
Here and in the sequel, we use the exponential profile $\alpha(r)=Me^{-ar^\beta}$.

We next consider $U_\sigma(z)=z\log^\sigma(e+z)$, $z\geq0$, with $\sigma\ge1$.

\begin{proposition}\label{tr:usigma}
Let $p>1$, $\beta>0$ and $k>0$.
The integral $\int_0^\infty (U_\sigma^*)'_+(u) e^{-ku^{\frac{\beta}{p}}}\,du$
is finite if and only if
$\beta\sigma>p$ and $k>0$, or $\beta\sigma=p$ and $k>1$.

If $\CI_\beta(a,M)$ holds and $\beta\sigma\ge p$, then
$\mathbf{T}_{p,U_\sigma}(c_1,c_2)$ holds with
\[
c_1=a^{-\frac{p}{\beta}} \bigl(2^{\frac{q}{\beta}}+1\bigr)^{p-1},
\qquad
c_2=c_1M\left[(e+1)F_{p,\beta,\sigma}+\Gamma\left(1+\frac{p}{\beta}\right)\right],
\]
where
\begin{equation}\label{tr:usigma-f}
F_{p,\beta,\sigma}
=\int_0^\infty\exp\left(u^{\frac{1}{\sigma}}-2u^{\frac{\beta}{p}}\right)\,du.
\end{equation}
\end{proposition}

\begin{proof}
If $\ell=\log(e+z)\ge1$, differentiation yields
\begin{equation}\label{tr:usigma-derivatives}
U_\sigma'(z)=\ell^\sigma+\frac{\sigma z\ell^{\sigma-1}}{e+z},
\quad
U_\sigma''(z)=\frac{\sigma\ell^{\sigma-2}}{(e+z)^2}
\bigl[(z+2e)\ell+(\sigma-1)z\bigr]>0.
\end{equation}
From the convexity of $v\mapsto v^\sigma$ with $\sigma\ge1$, it follows
$\ell^\sigma\le U_\sigma'(z)\le\ell^\sigma+\sigma\ell^{\sigma-1}
\le(\ell+1)^\sigma$.
For $u\le U_\sigma'(0)=1$, the unique maximizer
in $U_\sigma^*(u)$ ($=\sup_{z\ge0}z\bigl[u-\log^\sigma(e+z)\bigr]$) is $z=0$,
and $(U_\sigma^*)'_+(u)=0$.
For $u>1$, the maximizer $z_u$ in $U_\sigma^*(u)$ ($=\sup_{z\ge0}\bigl[z u-U_\sigma(z)\bigr]$) satisfies
$u=(U_\sigma)'(z_u)$, and $(U_\sigma^*)'(u)=(U_\sigma')^{-1}(u)=z_u$.
The bounds on $U_\sigma'$ yield
\begin{equation}\label{tr:usigma-conjugate}
e^{u^{{1}/{\sigma}}-1}-e\le(U_\sigma^*)'(u)\le e^{u^{{1}/{\sigma}}}-e.
\end{equation}
Therefore,
$\int_0^\infty (U_\sigma^*)'_+(u) e^{-ku^{\frac{\beta}{p}}}\,du$
is finite if $\beta\sigma>p$ and $k>0$, or $\beta\sigma=p$ and $k>1$;
and diverges if $\beta\sigma=p$ and $k<1$, or $\beta\sigma<p$ and $k>0$.
When $\beta\sigma=p$ and $k=1$, the integrand is bounded
below by $e^{-1}-ee^{-u^{1/\sigma}}\to e^{-1}>0$
as $u\to\infty$, so the integral diverges.

Let $\widehat U(z)=U_\sigma(z)-U_\sigma(1)z$.
Therefore, we have $\widehat U(1)=0$,
$\widehat U^*(u)=U_\sigma^*(u+U_\sigma(1))$ from the definition of the conjugate transform,
and $0\leq \widehat U^*(0)\le U_\sigma(1)$ by the fact that the supremand
$U_\sigma(1)z-U_\sigma(z)$ is at most $U_\sigma(1)z|_{z=1}=U_\sigma(1)$ for $z\le1$ and nonpositive for $z\ge1$.
It follows from \eqref{tr:usigma-conjugate}, $(u+U_\sigma(1))^{1/\sigma}\le u^{1/\sigma}+U_\sigma(1)^{1/\sigma}$ for $\sigma\geq1$ and $e^{U_\sigma(1)^{1/\sigma}}=e+1$
that $(\widehat U^*)'_+(u)\le(e+1)e^{u^{1/\sigma}}$ for $u\ge0$.

Choose $k_{t_1}=2$, $k_{t_2}=1$ in Proposition~\ref{tr:general}.
Then $J_{\widehat U}(t_1)\le M(e+1)F_{p,\beta,\sigma}$,
$J_\alpha(t_2)=M\Gamma(1+p/\beta)$, and
$p(t_1+t_2)^{p-1}=c_1$. If $\nu$ has finite entropy, then
$\mathcal U_{\widehat U}(\nu)=\mathcal U_{U_\sigma}(\nu)-U_\sigma(1)$.
In \eqref{tr:general-bound}, the constant contribution
$c_1(\widehat U^*(0)-U_\sigma(1))$ is nonpositive, giving the stated
coefficients. For infinite entropy the bound holds trivially.
Moreover, the integrand of \eqref{tr:usigma-f} is at most $e$ on $[0,1]$ and
at most $e^{-u^{\beta/p}}$ on $[1,\infty)$, whence
$F_{p,\beta,\sigma}\leq e+\Gamma(1+\frac{p}{\beta})<\infty.$
\end{proof}

Note that when $\beta\sigma=p$, $F_{p,\beta,\sigma}=\Gamma(\sigma+1)$.

For $1<p\le2$, one can also derive non-tight transport
estimates from \cite[Theorem~2.19]{GRS} by using the metric
$\widetilde d=d^{p/2}$.
These estimates can be used in the subsequent proofs,
where the local slopes and geodesics are taken with respect
to the original metric $d$.
In fact, for $1<p\le2$, $\widetilde d=d^{p/2}$ is a complete separable
metric with the same topology as $d$, and
$T_2^{\widetilde d}(\nu,\mu)=T_p^d(\nu,\mu),$ $A_{\widetilde d}^{\,r}=A_d^{\,r^{2/p}}.$
Thus $\CI_\beta(a,M)$ for $d$ becomes $\CI_{2\beta/p}(a,M)$ for $\widetilde d$.
Applying \cite[Theorem~2.19]{GRS} to this metric also yields
finite non-tight transport coefficients for $H(\cdot\mid\mu)$
when $\beta\ge p$ and for $U_\sigma$ when $\beta\sigma\ge p$.

To end this section, we show the necessity of exponent ranges
$\beta\ge p$ and $\beta\sigma\ge p$ in Propositions~\ref{tr:boltz} and \ref{tr:usigma}.

\begin{proposition}\label{tr:necessity}
Let $p>1$ and $\beta>0$. There exists a probability measure
$\mu_\beta$ on $\mathbb R$ satisfying
$\CI_\beta(a_\beta,M_\beta)$ for some $a_\beta,M_\beta>0$.
For $\mu_\beta$, the following assertions hold:

If $\beta<p$, there do not exist finite constants $C,D\ge0$
such that, for every $f\in\mathcal D_\beta=
\left\{f\in\Lip_b(\mathbb R):
\int_{\mathbb R}f\dd\mu_\beta=1,\ \inf_{\mathbb R}f>0\right\}$,
\[W_p(f\mu_\beta,\mu_\beta)^p
\leq C H(f\mu_\beta\mid\mu_\beta)+D.\]

If $\sigma\geq 1$ and $\beta\sigma<p$, there do not exist finite
constants $C,D\ge0$ such that, for every $f\in\mathcal D_\beta$,
\[
W_p(f\mu_\beta,\mu_\beta)^p
\leq C\mathcal U_{U_\sigma}(f\mu_\beta)+D.
\]
\end{proposition}

\begin{proof}
Let $\mu_\beta(dx)=Z_\beta^{-1}e^{-|x|^\beta}\,dx$ on $\mathbb R$,
where $Z_\beta=\int_{\mathbb R}e^{-|x|^\beta}\,dx$.
It has all finite moments and
$L_\beta:=\int e^{|x|^\beta/2}\dd\mu_\beta=2^{1/\beta}$.
Choose $R_0$ with $\mu_\beta([-R_0,R_0])>1/2$. Every set $A$ with mass at least
$1/2$ meets this interval at some $y\in[-R_0,R_0]\cap A$.
For $r\ge2R_0$, we have $[-r/2,r/2]\subseteq A^r$,
since $d(x,A)\le d(x,y)\le r/2+R_0\le r$
whenever $|x|\le r/2$.
Markov's inequality implies that
$\mu_\beta(\mathbb R\setminus A^r)\le \mu_\beta\!\left\{e^{|x|^\beta/2}>e^{(r/2)^\beta/2}\right\}\le L_\beta e^{-(r/2)^\beta/2}.$
For $r<2R_0$, $\mu_\beta(\mathbb R\setminus A^r)\le\tfrac12
\le \frac12 e^{a(2R_0)^\beta} e^{-ar^\beta}$ for any $a>0$.
Thus $\mu_\beta$ satisfies $\CI_\beta(a_\beta,M_\beta)$
on $\mathbb R$ with $a_\beta=2^{-\beta-1}$ and
$M_\beta=\max\{L_\beta,e^{a_\beta(2R_0)^\beta}/2\}$.

For $R\ge1$, choose a globally Lipschitz function $0\le\eta_R\le1$
supported in $[R,R+2]$ and equal to one on $[R+1/2,R+3/2]$.
Let $m_R=\int_{\mathbb R}\eta_R\dd\mu_\beta$, $f_R=(1/2)(1+\eta_R/m_R)$.
Then $f_R\in\mathcal D_\beta$, and
\begin{equation}\label{tr:mass-bound}
0<\frac1{Z_\beta}e^{-(R+2)^\beta}\leq \frac1{Z_\beta}\int_{R+1/2}^{R+3/2} e^{-x^\beta}\,dx
\leq m_R\le1.
\end{equation}
Let $\nu_R=f_R\mu_\beta$. It follows from the symmetry of $\mu_\beta$
and $\eta_R$ supported in $[R,R+2]$ that
\[
\int x\dd\nu_R-\int x\dd\mu_\beta=\frac12\int x\frac{\eta_R}{m_R}\dd\mu_\beta\ge \frac{R}{2}.
\]
This, together with  $T_p(\nu_R,\mu_\beta)=\int_{\mathbb R^2}|x-y|^pd\pi(x,y)$
where $\pi$ is the optimal coupling of $\nu_R$, $\mu_\beta$,
and Jensen's inequality, implies
\begin{equation}\label{tr:counter-lower}
T_p(\nu_R,\mu_\beta)\geq\left|\int_{\mathbb R^2}(x-y)d\pi(x,y)\right|^p
=\left|\int x\,d\nu_R-\int yd\mu_\beta\right|^p\geq\left(\frac{R}{2}\right)^p.
\end{equation}

By the convexity of $\Phi(z)=z\log z$, and
$f_R=(1/2)(1+\eta_R/m_R)$, it deduces
\[
H(\nu_R\mid\mu_\beta)\le \frac12\int \left(\frac{\eta_R}{m_R}\right)\log \left(\frac{\eta_R}{m_R}\right)d\mu_\beta
\le \frac12\log\left(\frac{1}{m_R}\right)
=O(R^\beta),
\]
where the second inequality follows from
$0\leq\eta_R\leq1$ and $\int \frac{\eta_R}{m_R}\dd\mu_\beta=1$,
and the last equality follows from \eqref{tr:mass-bound}.
By the convexity of $U_\sigma(z)=z\log^\sigma(e+z)$, we also have
\[
\mathcal U_{U_\sigma}(\nu_R)
\le\frac12U_\sigma(1)+\frac12\log^\sigma\left(e+\frac{1}{m_R}\right)
=O(R^{\beta\sigma}).
\]
If either proposed inequality held with fixed finite $C,D$,
dividing by \(R^p\), applying the above estimates, and passing to the limit as
$R\to\infty$ yields a contradiction to \eqref{tr:counter-lower}
when $\beta<p$ or $\beta\sigma<p$, respectively.
\end{proof}

\section{The \texorpdfstring{$L^q$}{Lq}-log-Sobolev inequalities}\label{lsi:section}

Let $p\ge2$, $q=p/(p-1)\in(1,2]$, and $\kappa\le0$.
In this section, we prove Theorem~\ref{main:lsi} by using a defect parameter $r$.
We first combine the non-tight transport inequality with HWI to obtain
a defective log-Sobolev inequality
under the curvature contribution $G(r)<r$.
The median estimate then removes the defect whenever $r<\log 2$.
The threshold in the theorem is obtained by optimizing over admissible
transport coefficients and defects.

The next proposition absorbs the curvature term.

\begin{proposition}\label{lsi:absorb}
Let $c_1,c_2>0$, and let $G(s)=(|\kappa|/2)(c_1s+c_2)^{2/p}$ for $s\ge0$.
Assume that the HWI inequality \eqref{eq:hwi-boltz} and the transport inequality $\mathbf{T}_p(c_1,c_2)$ hold for the measures $\nu=f\mu$ with $f\in\mathcal D$.
If $G(r)<r$ for $r>0$, then
\[
\lambda_r=\frac{p(r-G(r))}{c_1r+c_2}>0,\qquad
\Delta_r=\frac{c_2+(1-{2}/{p})c_1G(r)}{c_1r+c_2}>0,
\]
and, for every $h\in\Lip_b(X)$,
\begin{equation}\label{lsi:defective}
\Ent_\mu(|h|^q) \le L_r\int_X|D^-h|^q\dd\mu+r\int_X|h|^q\dd\mu,\qquad
L_r=\frac{q^{q-1}\lambda_r^{-{1}/{(p-1)}}}{\Delta_r}.
\end{equation}
\end{proposition}

\begin{proof}
For fixed $f\in\mathcal D$, we write $\nu=f\mu$, $H=H(\nu\mid\mu)$,
$I=I_q(\nu\mid\mu)$, and $W=W_p(\nu,\mu)$ for brevity.
The finiteness of $H$ and $I$ follows from $f\in\mathcal D$.
The transport estimate $\mathbf{T}_p(c_1,c_2)$ makes $W$ finite.

We now use the HWI inequality \eqref{eq:hwi-boltz} to show the required inequality.
Young's inequality, for $\lambda>0$, gives
\[
WI^{\frac{1}{q}}
\le\frac{\lambda}{p}W^p+\frac{\lambda^{-{q}/{p}}}{q}I
\le\frac{\lambda c_1}{p}H+\frac{\lambda c_2}{p}
+\frac{\lambda^{-{q}/{p}}}{q}I.
\]
By $\mathbf{T}_p(c_1,c_2)$ and the concavity of $G$ as $2/p\le1$,
we have $(1/2)|\kappa|W^2\leq G(H)\le G(r)+G'(r)(H-r)$.
Therefore, it follows from \eqref{eq:hwi-boltz} that
\[
\left(1-G'(r)-\frac{\lambda c_1}{p}\right)H
\leq\frac{\lambda^{-{q}/{p}}}{q}I
+G(r)-rG'(r)+\frac{\lambda c_2}{p}.
\]
When $\lambda=\lambda_r$, we have
$1-G'(r)-\frac{\lambda_rc_1}{p}=\Delta_r$,
and $G(r)-rG'(r)+\frac{\lambda_rc_2}{p}=r\Delta_r$.
Clearly, $\lambda_r>0$ and $\Delta_r>0$, since $G(r)<r$, $p\ge2$ and $c_2>0$.
Therefore,
\begin{equation}\label{lsi:density-defect}
H\le\frac{\lambda_r^{-{q}/{p}}}{q\Delta_r}I+r.
\end{equation}

For nonnegative $h\in\Lip_b(X)$ and $\varepsilon>0$, let
$Z_\varepsilon=\int_X(h+\varepsilon)^q\dd\mu,$ and
$f_\varepsilon=\frac{(h+\varepsilon)^q}{Z_\varepsilon}
\in\mathcal D.$
It follows from the chain rule for nondecreasing $C^1$ compositions that
$|D^-f_\varepsilon|
=\frac{q(h+\varepsilon)^{q-1}}{Z_\varepsilon}|D^-h|,$ and
\[
I_q(f_\varepsilon\mu\mid\mu)
=\frac{q^q}{Z_\varepsilon}\int_X|D^-h|^q\dd\mu,\quad
Z_\varepsilon H(f_\varepsilon\mu\mid\mu)=\Ent_\mu((h+\varepsilon)^q).\]
Applying \eqref{lsi:density-defect} to $f_\varepsilon$ and multiplying
by $Z_\varepsilon$, we have
\[
\Ent_\mu((h+\varepsilon)^q)
\le L_r\int_X|D^-h|^q\dd\mu+rZ_\varepsilon.
\]
Since $h$ is bounded, the dominated convergence theorem implies
\eqref{lsi:defective} for nonnegative $h$ as $\varepsilon\to0^+$.
Proposition~\ref{app:real} extends \eqref{lsi:defective} to every
real-valued $h\in\Lip_b(X)$ with the same constants.
\end{proof}

We now use the $L^q$-Poincar\'e inequality obtained in
Corollary~\ref{poi:small-entropy} to tighten the non-tight log-Sobolev inequality.
	
\begin{proposition}\label{lsi:tightening}
Let $1<q\le2$, $L\ge0$, and $0\le r<\log2$.
If the inequality
\[
\Ent_\mu(|f|^q)\le L\int_X|D^-f|^q\dd\mu+r\int_X|f|^q\dd\mu
\]
holds for every $f\in\Lip_b(X)$, then so does
\begin{equation}
\Ent_\mu(|f|^q)\le C_q(L,r)\int_X|D^-f|^q\dd\mu.
\end{equation}
One may take $C_q(L,0)=L$ and, for $0<r<\log2$,
\begin{equation}\label{lsi:tight-constant}
C_q(L,r)=
\begin{cases}
\displaystyle16L\left(1+\frac{2^{2-q}(r+1)}{\log2-r}\right),
&1<q<2,\\[6pt]
\displaystyle L\left(1+\frac{r+2}{\log2-r}\right),
&q=2.
\end{cases}
\end{equation}
\end{proposition}
	
\begin{proof}
From $\chi_q=2^{2-q}$, Corollary~\ref{poi:small-entropy} gives
\begin{equation}\label{lsi:poincare}
\int_X\left|f-\int_X f\dd\mu\right|^q\dd\mu\le\frac{\chi_q L}{\log2-r}\int_X|D^-f|^q\dd\mu.
\end{equation}
We may assume $r>0$. For $f\in\Lip_b(X)$, we set
$\bar f=\int_X f\dd\mu$.
For $1<q<2$, \cite[Lemmas~3.3 and~3.6]{BZ05} applied to $f-\bar f$ yield
\begin{equation}\label{lsi:rothaus}
\Ent_\mu(|f|^q)\le16\left\{\Ent_\mu(|f-\bar f|^q)+\int_X|f-\bar f|^q\dd\mu\right\}.
\end{equation}
Then it follows from the assumption for $f-\bar f$ that
\[\Ent_\mu(|f|^q)\le16\left(L\int_X|D^-f|^q\dd\mu+(r+1)\int_X|f-\bar f|^q\dd\mu\right).\]
This, combine with \eqref{lsi:poincare} gives the result for $1<q<2$.
For $q=2$, Rothaus's lemma \cite{Rothaus} gives $\Ent_\mu(f^2)\le\Ent_\mu((f-\bar f)^2)+2\Var_\mu(f)$, which gives
the result by the same argument.
\end{proof}

Recall the admissible set $\mathcal A_{p,\beta}$
defined in Section~\ref{tr:section},
i.e., $\mathcal A_{p,\beta}=(1,\infty)$ when $\beta=p$, and
$\mathcal A_{p,\beta}=(0,\infty)$ when $\beta>p$.
For fixed $C,b>0$, we have from $p\ge2$ that
\[
\frac{d}{dr}\frac{r}{[C(r+b)]^{2/p}}
=C^{-2/p}
\frac{b+(1-2/p)r}{(r+b)^{1+2/p}}>0.
\]
Consequently,
$\sup_{0<r<\log 2}\frac{r}{[C(r+b)]^{2/p}}=\frac{\log 2}{[C(\log 2+b)]^{2/p}}.$
Then we have the equivalent representation
of the threshold in Theorem~\ref{main:lsi}:
\begin{equation}\label{lsi:tau}
\tau^{\log}_{p,\beta}(M)
=\sup_{\substack{A\in\mathcal A_{p,\beta},\ B>0\\
0<r<\log 2}}
\frac{r}{\left\{(A^{q/\beta}+B^{q/\beta})^{p-1}
[r+b^{\log}_{p,\beta,M}(A,B)]\right\}^{2/p}}.
\end{equation}

For comparison, replacing
the logarithmic defect $b^{\log}_{p,\beta,M}(A,B)$
in \eqref{tr:boltz-log-defect} by its linearized
upper bound $M(F_{p,\beta}(A)+G_{p,\beta}(B))$,
we define the corresponding linearized threshold
\begin{equation}\label{lsi:tau-old}
\tau_{p,\beta}(M):=
\sup_{\substack{A\in\mathcal A_{p,\beta}\\ B>0}}
\frac{\log 2}
{\left\{(A^{q/\beta}+B^{q/\beta})^{p-1}
[\log 2+M(F_{p,\beta}(A)+G_{p,\beta}(B))]
\right\}^{2/p}}.
\end{equation}
We next show that the logarithmic threshold
$\tau^{\log}_{p,\beta}(M)$ strictly improves
the linearized threshold $\tau_{p,\beta}(M)$,
even after optimization over $A$ and $B$.

\begin{proposition}\label{lsi:log-improvement}
For $p\ge2$, $\beta\ge p$, and $M>0$,
\begin{equation}\label{lsi:tau-bound}
0<\tau_{p,\beta}(M)<\tau^{\log}_{p,\beta}(M)
\le\frac{\log2}{[M\Gamma(1+{p}/{\beta})]^{{2}/{p}}}<\infty.
\end{equation}
\end{proposition}

\begin{proof}
The positivity of $\tau_{p,\beta}(M)$ is an immediate consequence
from its definition.
Set $s=\beta/p\ge1$ and
\[
D_{\mathrm{lin}}(A,B)
=
(A^{\frac{q}{\beta}}+B^{\frac{q}{\beta}})^{p-1}
[\log2+M(F_{p,\beta}(A)+G_{p,\beta}(B))],~~ \forall A\in\mathcal A_{p,\beta}, B>0.
\]
We first show that $D_{\mathrm{lin}}$ attains its minimum.
Since $D_{\mathrm{lin}}(A,B)\ge (\log 2)\max\{A,B\}^{1/s}$,
the condition $D_{\mathrm{lin}}(A,B)\le t$, for fixed $t>0$,
implies that both $A$ and $B$ are bounded above.
From a change of variables and the monotone
convergence theorem, it follows that
\[
A^{1/s}F_{p,\beta}(A)
=\int_0^\infty e^{A^{-1/s}v-v^s}\,dv
\longrightarrow\infty,
\quad\text{as } A\rightarrow\inf\mathcal A_{p,\beta}.
\]
Since $D_{\mathrm{lin}}(A,B)\ge MA^{1/s}F_{p,\beta}(A)$,
$A$ is far away from the lower endpoint of $\mathcal A_{p,\beta}$.
The bound $D_{\mathrm{lin}}(A,B)\geq M\Gamma(1+1/s)(A/B)^{1/s}$
shows that $B$ is not close to $0^+$.
Therefore all sublevel sets $\left\{(A,B)\in\mathcal A_{p,\beta}\times(0,\infty):
D_{\mathrm{lin}}(A,B)\le t\right\}$, $t>0$
are compact, and the continuity
implies the existence of a minimizing pair $(A_*,B_*)$.

For the pair $(A_*,B_*)$, $\log(1+x)<x$ for $x>0$ gives
\[(A_*^{\frac{q}{\beta}}+B_*^{\frac{q}{\beta}})^{p-1}
[\log2+b^{\log}_{p,\beta,M}(A_*,B_*)]
<D_{\mathrm{lin}}(A_*,B_*).\]
The linearized threshold optimizes at $(A_*,B_*)$, which is
strictly smaller than the optimized logarithmic threshold.

Finally, $(A^{q/\beta}+B^{q/\beta})^{p-1}\ge B^{p/\beta}$ implies
$(A^{\frac{q}{\beta}}+B^{\frac{q}{\beta}})^{p-1}MG_{p,\beta}(B)
\ge M\Gamma(1+\frac{p}{\beta})$,
which proves the upper bound $\tau^{\log}_{p,\beta}(M)$.
\end{proof}

We are now in a position to prove Theorem~\ref{main:lsi}.

\begin{proof}[Proof of Theorem~\ref{main:lsi}]
By the assumption of \eqref{eq:main-threshold} and \eqref{lsi:tau},
we can choose
$A,B$ and $0<r<\log2$ such that
\[
\frac{|\kappa|}{2a^{{2}/{\beta}}} < \frac{r}{\{(A^{{q}/{\beta}}+B^{{q}/{\beta}})^{p-1} [r+b^{\log}_{p,\beta,M}(A,B)]\}^{{2}/{p}}}.
\]
We write
$c_1=a^{-p/\beta}(A^{q/\beta}+B^{q/\beta})^{p-1}$, and $c_2=c_1 b^{\log}_{p,\beta,M}(A,B)$.
Proposition~\ref{tr:boltz}
implies $\mathbf{T}_p(c_1,c_2)$, and
$$G(r)=\frac{|\kappa|}{2}(c_1r+c_2)^{\frac{2}{p}}<r.$$
By Proposition~\ref{app:hwi}, the condition $\EC_p(\kappa)$ implies HWI \eqref{eq:hwi-boltz}.

Since $G(r)<r$, Proposition~\ref{lsi:absorb}
gives a defective log-Sobolev inequality
\begin{equation*}
\Ent_\mu(|h|^q) \le L_r\int_X|D^-h|^q\dd\mu+r\int_X|h|^q\dd\mu,
\end{equation*}
where $L_r$ is defined in \eqref{lsi:defective}.
By $r<\log 2$,
Proposition~\ref{lsi:tightening} removes the defect and implies that, for every $f\in\Lip_b(X)$,
\[
\Ent_\mu(|f|^q)\le C_q(L_r,r)\int_X|D^-f|^q\dd\mu.
\]
The resulting constant $C_q(L_r,r)$ depends only on
$p,\beta,a,M$ and $\kappa$.
\end{proof}

Note that, when $\kappa=0$, the threshold condition
$0<\tau^{\log}_{p,\beta}(M)$
is automatically satisfied by \eqref{lsi:tau-bound}.
When $\kappa>0$,
we reduce \eqref{eq:hwi-boltz} to the case of
$\kappa=0$ as
\begin{equation*}
H(\nu\mid\mu)
\leq W_p(\nu,\mu)I_q(\nu\mid\mu)^{\frac{1}{q}}-\frac{\kappa}{2}W_p(\nu,\mu)^2
\leq W_p(\nu,\mu)I_q(\nu\mid\mu)^{\frac{1}{q}}.
\end{equation*}
Thus, under $\CI_\beta(a,M)$ with $\beta\ge p\ge2$, Theorem \ref{main:lsi} follows without an additional
curvature-concentration condition.

For $q=2$, the constant in \eqref{lsi:tight-constant}
strictly improves the bound in
\cite[Proposition~3.3]{GRS}.
Indeed, for $L>0$ and $0<r<\log 2$, it follows from
$2-e^r<2(\log 2-r)$ that
\begin{equation}\label{comparedGRS}
L\left(1+\frac{r+2}{\log 2-r}\right)
<
L\left(1+\frac{2(r+2)}{2-e^r}\right).
\end{equation}

\section{The \texorpdfstring{$L^q$}{Lq}-Poincar\'e inequalities}\label{poi:section}
In this section, we fix $p>1$, $q=p/(p-1)$, and $1\le\sigma\le p$, and
$U_\sigma(z)=z\log^\sigma(e+z),z>0$. Clearly, $U_\sigma(1)>1$.
For $h\in\Lip_b(X)$, write
\[\bar h=\int_X h\dd\mu,\qquad \mathcal E_q(h)=\int_X |D^-h|^q\dd\mu.\]
We first prove an $L^q$-Poincar\'e inequality
that only assumes HWI and the non-tight transport inequality.

\begin{theorem}[$L^q$-Poincar\'e from HWI and non-tight transport]
\label{poi:abstract}
Let $(X,d,\mu)$ be a complete separable metric probability space
with $\mu\in\mathcal P_p(X)$. Suppose that the $U_\sigma$-HWI
inequality \eqref{eq:hwi-u} holds for every $f\in\mathcal D$
and that $\mathbf{T}_{p,U_\sigma}(c_1,c_2)$ holds with $c_1>0$ and $c_2\ge0$.
Then there exists $C=C(p,\sigma,c_1,c_2)<\infty$ such that
\[
 \|h-\bar h\|_q^q\le C\mathcal E_q(h),
 \qquad\text{for every }h\in\Lip_b(X).
\]
\end{theorem}

\subsection{An inverse substitution and non-tight \texorpdfstring{$L^q$}{Lq}-Poincar\'e estimate}
Under the hypotheses of Theorem~\ref{poi:abstract},
fix $f\in\mathcal D$ and write $\nu=f\mu$,
$W=W_p(\nu,\mu)$ and $I=I_{q,U_\sigma}(\nu\mid\mu)$.
By \eqref{eq:hwi-u}, Young's inequality and $\mathbf{T}_{p,U_\sigma}(c_1,c_2)$,
for every $\lambda>0$ we have
\[
\mathcal U_{U_\sigma}(\nu)-U_\sigma(1)
\leq WI^{\frac1 q}
\leq\frac{\lambda W^p}{p}+\frac{\lambda^{-\frac{q}{p}} I}{q}
\leq \frac{\lambda}{p}\bigl(c_1\mathcal U_{U_\sigma}(\nu)+c_2\bigr)
+\frac{\lambda^{-\frac{q}{p}}}q I .
\]
Choosing $\lambda=p/(2c_1)$, we have
\begin{equation}\label{poi:young}
\mathcal U_{U_\sigma}(\nu)\le bI+d_0,\qquad
b=\frac2q\left(\frac{2c_1}{p}\right)^{q/p},\qquad
d_0=2U_\sigma(1)+\frac{c_2}{c_1}.
\end{equation}

\begin{lemma}\label{poi:inverse}
Assume that \eqref{poi:young} holds on $\mathcal D$.
Then, for every $f\in\mathcal D$,
\begin{equation}\label{poi:inverse-estimate}
1\le b(\sigma(\sigma+1))^q\int_X\frac{|D^-f|^q}{f^{q-1}}\dd\mu
+d_0\int_XU_\sigma^{-1}(f)\dd\mu.
\end{equation}
\end{lemma}

\begin{proof}
Let $\ell=\log(e+z)$. By \eqref{tr:usigma-derivatives},
we have $U_\sigma'(z)\ge\ell^\sigma$ and
$0<U_\sigma''(z)\leq \frac{\sigma\ell^{\sigma-1}}{e+z}\frac{\sigma z+2e}{e+z}
\leq \frac{\sigma(\sigma+1)\ell^{\sigma-1}}{e+z} $.
Thus, for $z>0$,
\begin{align}\nonumber
z\left(\frac{U_\sigma''(z)}{U_\sigma'(z)}\right)^q
&\leq (\sigma(\sigma+1))^q z^{1-q}\ell^{-q}
= (\sigma(\sigma+1))^q U_\sigma(z)^{1-q}\ell^{\sigma(q-1)-q}\\\label{poi:weight}
&\leq (\sigma(\sigma+1))^q U_\sigma(z)^{1-q},
\end{align}
where the last inequality uses $\ell\ge1$ and
$\sigma(q-1)-q\le0$, which is equivalent to $\sigma\le p$.

Choose $L>0$ such that $U_\sigma^{-1}(f/L)$ has integral one.
Indeed, since $f\in\mathcal D$ takes values in some interval $[a_0,a_1]\subset(0,\infty)$,
the map $l\mapsto\int_XU_\sigma^{-1}(f/l)\dd\mu$ is continuous and strictly
decreasing from infinity to zero.
Moreover, $U_\sigma'\ge1$ implies
that $U_\sigma^{-1}$ is Lipschitz, and then $ U_\sigma^{-1}(f/L)\in\mathcal D$.
We also have $1/L=\int_X U_\sigma(U_\sigma^{-1}(f/L))\dd\mu\ge U_\sigma(1)>1$.
Since $U_\sigma^{-1}$ is concave and $U_\sigma^{-1}(0)=0$, we have
$U_\sigma^{-1}(f)\ge LU_\sigma^{-1}(f/L)$,
hence $L\le\int_XU_\sigma^{-1}(f)\dd\mu$.

For $\nu=g\mu$ with $g=U_\sigma^{-1}(f/L)$,
we have $|D^-g|=|D^-f|/(LU_\sigma'(g))$.
Using \eqref{poi:weight} and $U_\sigma(g)=f/L$, we get
\begin{align*}
L I_{q,U_\sigma}(g\mu\mid\mu)
&=L^{1-q}\int_X g\left(\frac{U_\sigma''(g)}{U_\sigma'(g)}\right)^q
|D^-f|^q\dd\mu\\
 &\le \sigma^q(\sigma+1)^q\int_X\frac{|D^-f|^q}{f^{q-1}}\dd\mu .
\end{align*}
Then, using \eqref{poi:young} to $g\mu$ and multiplying by $L$,
we get \eqref{poi:inverse-estimate}, since
$1/L=\int_X U_\sigma(g)\dd\mu$ and $L\le\int_XU_\sigma^{-1}(f)\dd\mu$.
\end{proof}

Note that $U_\sigma^{-1}(t)\le t$ and $U_\sigma^{-1}(t)/t\to0$ as $t\to\infty$.
Hence, for every $\eta>0$ there exists a constant $C_\eta=C_\eta(q,\sigma)>0$
such that
\begin{equation}\label{poi:remainder}
U_\sigma^{-1}(t)\le \eta t+C_\eta t^{1/q},\qquad t\ge0 .
\end{equation}
Indeed, $U_\sigma^{-1}(t)\le\eta t$ for all sufficiently
large $t$. On the remaining bounded interval, the estimate
follows from $U_\sigma^{-1}(t)\le t$ and the boundedness
of $t^{1-1/q}$.

As a consequence of Lemma~\ref{poi:inverse}, we get
the next non-tight $L^q$-Poincar\'e inequality.

\begin{corollary}\label{poi:nontight}
Under the assumptions of Lemma~\ref{poi:inverse},
there exist $D_1>0$ and $D_2>0$, depending only on $p,\sigma,c_1,c_2$, such that
\begin{equation}\label{poi:defective}
 \|h\|_q^q\le D_1\mathcal E_q(h)+D_2\|h\|_1^q,
 \qquad h\in\Lip_b(X).
\end{equation}
\end{corollary}

\begin{proof}
Let $h\in\Lip_b(X)$ be bounded below by a positive constant.
Using Lemma~\ref{poi:inverse} to $f=h^q/\|h\|_q^q$,
and \eqref{poi:remainder} with $\eta=(2d_0)^{-1}$,
we obtain
\[\frac12\le b(q\sigma(\sigma+1))^q\frac{\mathcal E_q(h)}{\|h\|_q^q}
+d_0C_\eta\frac{\|h\|_1}{\|h\|_q}.\]
Then, one of the two terms on the right is greater
than or equal to $1/4$.
This derives \eqref{poi:defective}
with $D_1=4b(q\sigma(\sigma+1))^q$ and $D_2=(4d_0C_\eta)^q$.
Applying \eqref{poi:defective} to $h+\varepsilon \geq \varepsilon>0$ and taking
$\varepsilon\rightarrow0$,
we have \eqref{poi:defective} for all nonnegative $h\in\Lip_b(X)$.
Finally, it can be extended to all real-valued $h\in\Lip_b(X)$
by Proposition~\ref{app:real}.
\end{proof}

\subsection{A variance estimate and tightening}

Now we prove Theorem~\ref{poi:abstract}.

\begin{proof}[Proof of Theorem~\ref{poi:abstract}]
The proof includes two steps. We first obtain a variance estimate
and then remove the $L^1$ remainder in \eqref{poi:defective}.

\noindent\emph{Step 1. Estimating the variance.}
Let us derive a variance estimate
via perturbation of the constant density in \eqref{eq:hwi-u}.
For related arguments in the case $p=2$,
see \cite[Section~4.2]{GRS}.

Let $m=\min_{z\in [1/2,3/2]}U_\sigma''(z)>0,$
and $K=\max_{z\in [1/2,3/2]}z^{1/q}U_\sigma''(z)$.
For $h\in\Lip_b(X)$ with $\omega=\Osc(h)>0$,
we consider
\[f=1+\frac{h-\bar h}{2\omega},\qquad \nu=f\mu.\]
Since $|h-\bar h|\le\omega$ and $\int_X f\dd\mu=1$,
we have $f(X)\subset [1/2,3/2]$ and $f\in\mathcal D$.
Taylor's formula gives
\[
U_\sigma(f)-U_\sigma(1)
=U_\sigma'(1)(f-1)+\frac12U_\sigma''(\xi_x)(f-1)^2.
\]
Then it follows from $\int_X(f-1)\dd\mu=0$ that
\[\mathcal U_{U_\sigma}(\nu)-U_\sigma(1)
\geq\frac m2\int_X(f-1)^2\dd\mu
=\frac{m}{8\omega^2}\Var_\mu(h).\]
By $\mathbf T_{p,U_\sigma}(c_1,c_2)$ and the monotonicity of
$U_\sigma$,
\[W_p(\nu,\mu)^p\le c_1\mathcal U_{U_\sigma}(\nu)+c_2
\leq c_1U_\sigma(3/2)+c_2.
\]
From $|D^-f|=|D^-h|/(2\omega)$, it has
\[
I_{q,U_\sigma}(\nu\mid\mu)
=\int_X f[U_\sigma''(f)]^q|D^-f|^q\dd\mu
\le\left(\frac{K}{2\omega}\right)^q\mathcal E_q(h).
\]
These estimates, together with \eqref{eq:hwi-u}, imply
\begin{equation}\label{poi:variance}
\Var_\mu(h)\le V_0\Osc(h)\mathcal E_q(h)^{\frac{1}{q}},\qquad
V_0=\frac{4K}{m}[c_1U_\sigma(3/2)+c_2]^{\frac{1}{p}}.
\end{equation}
This estimate is clearly true when $\Osc(h)=0$.

\noindent\emph{Step 2. Removing the remainder by truncation.}
The main result is trivial when $h$ is constant $\mu$-almost everywhere.
It remains to treat the case where $h$ is not constant $\mu$-almost everywhere.
By translation and positive rescaling,
we may assume $\bar h=0$ and $\|h\|_q=1$.
For $R>0$, we set
\[T_R(h)=h\mathbf{1}_{\{|h|\leq R\}}
+R~{\rm sgn}(h)\mathbf{1}_{\{|h|>R\}}.\]
This map is nondecreasing and $1$-Lipschitz with respect to $h$,
$|D^-T_R|\le|D^-h|$.
Thus, \eqref{poi:variance} and
$\Osc(T_R)\leq 2R$ give
\[\Var_\mu(T_R)\leq 2RV_0 \mathcal E_q(h)^{\frac{1}{q}}.\]
Since $\bar h=0$ and $\|h\|_q=1$, we have
\begin{align*}
    |\overline{T_R}|
    &=\left|\int_X(T_R-h)\dd\mu\right|
    \leq\|h-T_R\|_1\\
    &=\int_{\{|h|>R\}}(|h|-R)\dd\mu
    \leq\int_{\{|h|>R\}}|h|\dd\mu\\
    &\leq R^{1-q}\int_X|h|^q\dd\mu
    =R^{1-q}.
\end{align*}
Then, from the triangle inequality and the Cauchy-Schwarz inequality, it follows
\begin{align*}
\|h\|_1&\leq\|h-T_R\|_1+|\overline{T_R}|+\|T_R-\overline{T_R}\|_1
\leq 2R^{1-q}+\Var_\mu(T_R)^{1/2}\\
&\leq 2R^{1-q}+\sqrt{2RV_0 \mathcal E_q(h)^{\frac{1}{q}}}.
\end{align*}
By \eqref{poi:defective} and the fact $(a+b)^{\frac{1}{q}}\leq a^{\frac{1}{q}}+b^{\frac{1}{q}}$ for $a,b>0$, it shows
\[
1\le D_1^{\frac{1}{q}} \mathcal E_q(h)^{\frac{1}{q}}+D_2^{\frac{1}{q}}\|h\|_1
\le D_1^{\frac{1}{q}}\mathcal E_q(h)^{\frac{1}{q}}
+D_2^{\frac{1}{q}}\bigl(2R^{1-q}+\sqrt{2RV_0 \mathcal E_q(h)^{\frac{1}{q}}}\bigr).
\]
Choose $R=(8D_2^{\frac{1}{q}})^{\frac{1}{q-1}}$ such that
$2D_2^{\frac{1}{q}}R^{1-q}=\frac1 4$.
By the fact that $x\le \frac14+x^2,~x\ge0$, we get
$D_2^{\frac{1}{q}}\sqrt{2RV_0 \mathcal E_q(h)^{\frac{1}{q}}}
\leq \frac14+2RV_0D_2^{\frac 2 q}\mathcal E_q(h)^{\frac{1}{q}}.$
Therefore,
\[\frac12\le\bigl(D_1^{\frac{1}{q}}+2RV_0D_2^{\frac{2}{q}}\bigr)\mathcal E_q(h)^{\frac{1}{q}}.\]
For every $h\in\Lip_b(X)$ with $\|h-\bar h\|_q>0$,
applying the above inequality to $\frac{h-\bar h}{\|h-\bar h\|_q}$ gives
\[
\|h-\bar h\|_q^q\le C\mathcal E_q(h),\qquad
C=\bigl[2(D_1^{1/q}+2RV_0D_2^{2/q})\bigr]^q.
\]
The case $\|h-\bar h\|_q=0$ is trivial.
By construction, $C$ depends only on $p,\sigma,c_1$ and $c_2$.
\end{proof}

We next prove Theorem \ref{main:poincare}.

\begin{proof}[Proof of Theorem~\ref{main:poincare}]
By Proposition~\ref{app:hwi}, \eqref{eq:ec-u} implies \eqref{eq:hwi-u}.
Consider the rescaled metric $d'=a^{1/\beta}d$.
Then $\CI_\beta(a,M)$ with respect to $d$ becomes
$\CI_\beta(1,M)$ with respect to $d'$,
since $A_{d'}^r=A_d^{a^{-1/\beta}r}$ and then
$\mu(A_{d'}^r) \geq 1-Me^{-a(a^{-1/\beta}r)^\beta}
=1-Me^{-r^\beta}$.
Hence, $$W_{p,d'}=a^{1/\beta}W_{p,d},\qquad |D^-_{d'}h|=a^{-1/\beta}|D^-_d h|,\qquad I_{q,U_\sigma,d'}=a^{-q/\beta}I_{q,U_\sigma,d},$$
and hence
\[W_{p,d'}I_{q,U_\sigma,d'}^{1/q}=W_{p,d}I_{q,U_\sigma,d}^{1/q}.\]
Thus the HWI inequality \eqref{eq:hwi-u}
is invariant under this rescaling.

Since $\beta\sigma\ge p$,
Proposition~\ref{tr:usigma} implies $\mathbf{T}_{p,U_\sigma}(c_1,c_2)$ for $d'$
with coefficients depending only on $p,\beta,\sigma,M$.
Applying Theorem~\ref{poi:abstract} in the metric $d'$ gives
\[
 \|h-\bar h\|_q^q
 \le D\int_X|D^-_{d'}h|^q\dd\mu
 =D a^{-q/\beta}\int_X|D^-_d h|^q\dd\mu ,
\]
where $D=D(p,\beta,\sigma,M)$. This proves \eqref{eq:main-poincare}.
In particular, for $\sigma=p$, the conclusion holds
for every $\beta\ge1$ under $\CI_\beta(a,M)$
and the HWI assumption \eqref{eq:hwi-u}.
\end{proof}

\section{A cusp example and geometric applications}\label{mod:section}

Theorems~\ref{main:lsi} and~\ref{main:poincare} require the entropy
convexity only along optimal transports to the reference measure $\mu$.
We first give an example in which the required entropy convexity holds
but global entropy convexity fails for every finite curvature bound.
We then give sufficient conditions for each entropy assumption
in terms of curvature bounds.

The following proposition gives an example,
which has the required entropy convexity without a global curvature bound.

\begin{proposition}\label{mod:cusp-separation}
Let $X=[0,1]$ with the Euclidean distance, $c=1/2$ and
$\varepsilon=1/32$. Consider the probability measure
\[\mu=\rho\dd x,\qquad \rho(x)=Z^{-1}e^{\varepsilon|x-c|},\qquad Z=\frac{2}{\varepsilon}(e^{\varepsilon/2}-1).\]
For every $p>1$, the space satisfies $\EC_p(0)$ and the
$U_1$-entropy interpolation inequality \eqref{eq:ec-u}.
Nevertheless, for every $p>1$ and $K\in\mathbb R$,
the Boltzmann entropy is not globally $K$-convex along $W_p$-geodesics.
In particular, the space does not satisfy $\mathrm{CD}(K,\infty)$
for any finite $K$.
\end{proposition}

\begin{proof}
\noindent\emph{Step 1. Estimating the displacement and the Jacobian.}
For a given $f\in\mathcal D$,
let $T:[0,1]\to [0,1]$ be the unique increasing map such that
$T_{\#}\mu=\nu=f\mu$, that is,
$\int_0^{T(x)}f(y) \dd \mu(y)=\int_0^x \dd \mu(y).$
It is the optimal transport map for the cost $|x-y|^p$
with $p>1$ by \cite[Theorem~2.9]{ST}.
Since the two densities are continuous and strictly positive,
the map $T$ is a $C^1$ bijection with $T'>0$.
We set $T_t=(1-t)\mathrm{id}+tT$, $\nu_t=(T_t)_\#\mu$ and
\[
D=\|T-\mathrm{id}\|_\infty,\quad
E=\int(1-T')_+^2\dd\mu,\quad m_\rho=\min\rho,\quad M_\rho=\max\rho.
\]
Since $T(0)=0$ and $T(1)=1$, it gets, for every $x\in[0,1]$,
$x-T(x)=\int_0^x(1-T')\dd s,
T(x)-x=\int_x^1(1-T')\dd s.$
Hence, by the Cauchy-Schwarz inequality and $\rho\ge m_\rho$,
\[
 D\le\int_0^1(1-T')_+\dd x
 \le\left(\int_0^1(1-T')_+^2\dd x\right)^{1/2}
 \le(E/m_\rho)^{1/2}.
\]
Since $\nu_t=(T_t)_\#\mu$ and $T_t'=1-t+tT'>0$,
the change of variables formula gives
\[
\rho(T_t(x))T_t'(x) \frac{d\nu_t}{d\mu}(T_t(x))=\rho(x).
\]
Hence,
\begin{align*}
z_t(x):=\log\frac{d\nu_t}{d\mu}(T_t(x))=\varepsilon\bigl(|x-c|-|T_t(x)-c|\bigr)
-\log(1-t+tT'(x)).
\end{align*}
Hence $z_0=0$ and $z_t-tz_1=\varepsilon C_t-J_t$, where
$$C_t=(1-t)|x-c|+t|T-c|-|T_t-c|, \quad J_t=\log(1-t+tT')-t\log T'.$$
If $ T'\le1$, the function $g(s)=-\log s-s^2/2$ is convex on $[T',1]$.
Then the inequality $g(1-t+tT')\le(1-t)g(1)+tg(T')$ implies
\begin{align*}
J_t\ge\frac12\bigl[(1-t)+tT'^2-(1-t+tT')^2\bigr]=\frac12t(1-t)(1-T')^2.
\end{align*}
If $T'>1$, the concavity of the logarithm gives
$J_t\geq (1-t)\log 1+t\log T'-t\log T'=0.$
Combining the two cases, we obtain
\[J_t\ge\frac12t(1-t)(1-T')_+^2.\]

Since $s\mapsto |s-c|$ is affine on both $[0,c]$
and $[c,1]$, we have $C_t(x)=0$ when $x$ and $T(x)$ lie on the same
sides of $c$.
Since $T$ is increasing, the two cases $x<c<T(x)$ and $T(x)<c<x$
cannot occur simultaneously.
By symmetry of $\mu$ about $c$, we may assume $x<c<T(x)$.
Let $u=c-x$. Using the identity $a+b-|a-b|=2\min\{a,b\}$, we have
\begin{align*}
C_t&=(1-t)u+t(T(x)-c)-\big|(1-t)u-t(T(x)-c)\big|\\
&=2\min\{(1-t)u,t(T(x)-c)\}\\
&\leq 2\min\{(1-t)u,t(D-u)\},
\end{align*}
where the inequality follows from $T-c\le \|T-\mathrm{id}\|_\infty-u=D-u$.
Since $(1-t)u-t(D-u)=u-tD$, we divide the integral at $u=tD$ and
use $\rho\le M_\rho$ to deduce that
\begin{align*}
\int C_t\dd\mu&\le 2M_\rho\int_0^D\min\{(1-t)u,t(D-u)\}\dd u\\
 &=2M_\rho\left[(1-t)\int_0^{tD}u\dd u
 +t\int_{tD}^D(D-u)\dd u\right]\\
&=M_\rho t(1-t)D^2.
\end{align*}

\noindent\emph{Step 2. Proving the two entropy inequalities.}
Take $\Phi(x)=x$ or $\Phi(x)=\log(e+e^x)$ for $x \in R$.
Since $z_t(x)=\log f_t(T_t(x))$, the quantity $F(t)=\int\Phi(z_t)\dd\mu$
equals $H(\nu_t\mid\mu)$ or $\mathcal U_{U_1}(\nu_t)$, respectively.
By convexity of $\Phi$, we have
$\Phi(0)\ge\Phi(z_t)-\Phi'(z_t)z_t$ and $\Phi(z_1)\ge\Phi(z_t)+\Phi'(z_t)(z_1-z_t).$ Then
\begin{align*}
\Phi(z_t)-(1-t)\Phi(0)-t\Phi(z_1)\leq\Phi'(z_t)(z_t-tz_1)=\Phi'(z_t)(\varepsilon C_t-J_t).
\end{align*}
In both cases $0<\Phi'\leq 1$. If $T'\le1$,
then $0<1-t+tT'\le1$.
Since $c=1/2$ and $T_t(x)\in[0,1]$, it has
$z_t(x)\geq-\varepsilon|T_t(x)-c|\geq-\varepsilon/2.$
Then, we get from $\Phi'(z)=1$ or
$\Phi'(z)=(1+e^{1-z})^{-1}$ that
\[\Phi'(z_t)\geq\frac{1}{1+e^{1+\varepsilon/2}}=:\eta.\]
Using the estimates of $C_t$ and $J_t$ from Step~1 and
$D^2\le E/m_\rho$, we obtain
\begin{align*}
F(t)-(1-t)F(0)-tF(1)&\le\varepsilon\int C_t\dd\mu-\eta\int_{\{T'\le1\}}J_t\dd\mu\\
&\le t(1-t)\left(\frac{\varepsilon M_\rho}{m_\rho}-\frac{\eta}{2}\right)E
\le0,
\end{align*}
since $2\varepsilon M_\rho/m_\rho=e^{1/64}/16<1/8<\eta$.
This proves $\EC_p(0)$ and \eqref{eq:ec-u} with $\sigma=1$.

\noindent\emph{Step 3. Failure of Global Entropy Convexity.}
Let $0<h<1/4$, and let $\lambda_0$ and $\lambda_1$ be
the uniform probability measures on $I_0=[c-2h,c-h]$ and $I_1=[c+h,c+2h]$, respectively.
For each $p>1$, the increasing rearrangement $x\mapsto x+3h$
is the unique optimal transport map.
Thus $W_p(\lambda_0,\lambda_1)=3h$, and
the unique midpoint $\lambda_{1/2}$ is uniform on $[c-h/2,c+h/2]$.
For the uniform probability measure $\lambda$ on any interval $I$
of length $h$ in $[0,1]$,
$\frac{d\lambda}{d\mu}=\frac Zh e^{-\varepsilon|x-c|}\mathbf1_I(x)$.
By the definition of relative entropy,
\[H(\lambda\mid\mu)=-\log h+\log Z-\varepsilon\int |x-c|\dd\lambda(x).\]
The last integral equals $3h/2$ at both endpoints $\lambda_0,\lambda_1$ and $h/4$ at the midpoint $\lambda_{1/2}$.
Hence,
\begin{equation}\label{cusp:no-global-curvature}
 H(\lambda_{1/2}\mid\mu)
 -\frac{H(\lambda_0\mid\mu)+H(\lambda_1\mid\mu)}2
 =\frac54\varepsilon h.
\end{equation}
If the Boltzmann entropy were globally $K$-convex,
then taking $t=1/2$ in \eqref{eq:global-ec} would give
\[\frac54\varepsilon h\leq -\frac K8 W_p(\lambda_0,\lambda_1)^2=-\frac98Kh^2,\]
which is impossible for small $h$.
In particular, taking $p=2$ shows that the space
does not satisfy $\mathrm{CD}(K,\infty)$
for any $K\in\mathbb R$.
\end{proof}

To end this paper, we give geometric sufficient conditions for $\EC_p$.

\begin{proposition}\label{mod:cd-entropy}
Let $(X,d,\mu)$ be a complete separable non-branching
geodesic metric probability space with
$\operatorname{supp}\mu=X$ satisfying
$\mathrm{CD}(K_0,N)$ for $1<N<\infty$.
Let $p>1$ and $\mu\in\mathcal P_p(X)$.
Then
\begin{enumerate}
\item If $p\ge2$, then $\EC_p(\min\{K_0,0\})$ holds.
\item If $K_0\ge0$, then $\EC_p(0)$ and
\eqref{eq:ec-u} hold for every $\sigma\ge1$.
\end{enumerate}
\end{proposition}

\begin{proof}
Let $\kappa=\min\{K_0,0\}$ and $\nu=f\mu$ with $f\in\mathcal D$.
Since $f$ is bounded, $\nu\in\mathcal P_p(X)$.
By monotonicity in the curvature bound, $\mathrm{CD}(\kappa,N)$ holds.
By \cite[Theorem~1.1 and the proof of Theorem~5.13, (5.24)]{ACCMS},
there exists a $p$-optimal dynamic plan $\Pi$ from $\nu$ to $\mu$
whose interpolation satisfies $\nu_t=(e_t)_\#\Pi=\rho_t\mu$.

Let $\alpha=d(\gamma_0,\gamma_1)\sqrt{-\kappa/(N-1)}$.
For $0<s<1$, define $B_s=\left(\frac{\sinh(s\alpha)}{s\sinh\alpha}\right)^{N-1}$
for $\alpha>0$, and $B_s=1$ for $\alpha=0$.
Since $\rho_0=f$ and $\rho_1=1$, it follows from \cite[(5.24)]{ACCMS} that
\begin{align*}
\rho_t(\gamma_t)^{-1/N}
\geq (1-t)\left(\frac{B_{1-t}}{f(\gamma_0)}\right)^{1/N}
+t B_t^{1/N}
\geq \left(\frac{B_{1-t}^{\,1-t}B_t^t}{f(\gamma_0)^{1-t}}\right)^{1/N}.
\end{align*}
Therefore,
\begin{equation}\label{geo:log-pointwise}
 \log\rho_t(\gamma_t)
 \le (1-t)\log f(\gamma_0)-(1-t)\log B_{1-t}-t\log B_t.
\end{equation}
From \cite[(7.2)]{Ohta09}, we have
$\log(B_{1-t}^{1-t}B_t^t)\geq\frac{\kappa}{2}t(1-t)d(\gamma_0,\gamma_1)^2$,
which shows
\[\log\rho_t(\gamma_t)\leq (1-t)\log f(\gamma_0)-\frac{\kappa}{2}t(1-t)d(\gamma_0,\gamma_1)^2.\]
For $p\ge2$, H\"older's inequality and the optimality of $\Pi$ give
\[
\int d(\gamma_0,\gamma_1)^2\dd\Pi\le\left(\int d(\gamma_0,\gamma_1)^p\dd\Pi\right)^{2/p}
 =W_p(\nu,\mu)^2.
\]
Since $(e_0)_\#\Pi=\nu$, $(e_t)_\#\Pi=\nu_t$ and $\kappa\le0$,
integration gives
\begin{align*}
H(\nu_t\mid\mu)
&=\int\log\rho_t(\gamma_t)\dd\Pi \leq (1-t)H(\nu\mid\mu)-\frac{\kappa}{2}t(1-t)\int d(\gamma_0,\gamma_1)^2\dd\Pi\\
&\leq (1-t)H(\nu\mid\mu)-\frac{\kappa}{2}t(1-t)W_p(\nu,\mu)^2.
\end{align*}
This proves the first assertion.

If $K_0\ge0$, then $\kappa=0$.
The logarithmic bound reduces to $\log\rho_t(\gamma_t)\le(1-t)\log f(\gamma_0)$.
The same argument gives $\EC_p(0)$ for every $p>1$.
Since $F_\sigma(s)=[\log(e+e^s)]^\sigma$ is increasing and convex for $\sigma\geq1$, we obtain
\[
 F_\sigma(\log\rho_t(\gamma_t))
 \le(1-t)F_\sigma(\log f(\gamma_0))+tF_\sigma(0).
\]
Since $\int F_\sigma(\log\rho_t(\gamma_t))\dd\Pi
=\int U_\sigma(\rho_t)\dd\mu$, integration gives \eqref{eq:ec-u}, as desired.
\end{proof}

{\bf Acknowledgements}
This work was supported by
the Natural Science Basic Research Program of Shaanxi Province of China (2026JC-YBMS-0065).

{\bf Data Availability}
No data was used for the research described in the article.

{\bf Conflict of interest}
The author has no conflict of interest to declare that is relevant to the content of this article.

\begingroup
\renewcommand{\baselinestretch}{1.0}\small
\setlength{\bibsep}{1pt}

\bigskip

\begin{samepage}

\noindent Denghui Wu\\
College of Science, Northwest A\&F University,
Yangling, Shaanxi 712100, China\\
E-mail: {\tt wudenghui66@nwafu.edu.cn, wudenghui66@163.com}
\medskip

\noindent Chunhui Zhang\\
College of Science, Northwest A\&F University,
Yangling, Shaanxi 712100, China\\
E-mail: {\tt chunhuizhang2025@163.com}

\end{samepage}
\endgroup

\end{document}